\documentclass[11pt]{article}

\usepackage[margin=1in]{geometry}
\usepackage{amsmath,amssymb,amsthm,mathtools}
\usepackage{booktabs,array,graphicx}
\usepackage{caption}
\usepackage[section]{placeins}
\usepackage{xcolor}
\usepackage{tikz}
\usetikzlibrary{positioning,arrows.meta,calc,shapes.geometric,fit}
\usepackage{algorithm}
\usepackage[noend]{algpseudocode}
\usepackage[colorlinks=true,linkcolor=blue!50!black,citecolor=blue!50!black,urlcolor=blue!50!black]{hyperref}

\newtheorem{theorem}{Theorem}
\newtheorem{proposition}[theorem]{Proposition}
\newtheorem{lemma}[theorem]{Lemma}

\theoremstyle{definition}
\newtheorem{definition}[theorem]{Definition}
\newtheorem{example}[theorem]{Example}
\newtheorem{assumption}{Assumption}
\theoremstyle{remark}
\newtheorem{remark}[theorem]{Remark}

\newcommand{\tw}{\operatorname{tw}}
\newcommand{\vars}{\operatorname{var}}
\newcommand{\R}{\mathbb{R}}
\newcommand{\N}{\mathbb{N}}
\newcommand{\cT}{\mathcal{T}}
\newcommand{\Gc}{G_{\rm core}}
\newcommand{\Hub}{G_{\rm hub}}
\newcommand{\GL}{G_{\rm lift}}
\newcommand{\wopt}{w^\star}

\definecolor{varc}{RGB}{50,90,160}
\definecolor{auxc}{RGB}{200,90,30}
\definecolor{hubc}{RGB}{170,30,60}
\definecolor{bagc}{RGB}{90,150,90}
\tikzset{
  var/.style={circle,draw=varc,fill=varc!12,thick,minimum size=6mm,inner sep=0pt,font=\small},
  aux/.style={rectangle,rounded corners=2pt,draw=auxc,fill=auxc!15,thick,minimum size=5.5mm,inner sep=1pt,font=\small},
  hub/.style={diamond,draw=hubc,fill=hubc!15,thick,minimum size=7.5mm,inner sep=0pt,font=\small},
  obj/.style={draw=varc,thick},
  con/.style={draw=hubc!70,thick,densely dashed},
  lift/.style={draw=auxc,thick},
  bag/.style={draw=bagc,fill=bagc!8,rounded corners=5pt,thick,inner sep=3pt,font=\small},
  sv/.style={var,minimum size=5.2mm,font=\footnotesize},
  sa/.style={aux,minimum size=4.8mm,font=\footnotesize,inner sep=0.5pt},
  sz/.style={hub,minimum size=6.5mm,font=\footnotesize},
}
\newcommand{\spider}[1]{%
  \node[sv] (#14) at (-1.9,0) {$x_4$}; \node[sv] (#13) at (-0.95,0) {$x_3$};
  \node[sv] (#12) at (0,0) {$x_2$};    \node[sv] (#15) at (0.95,0) {$x_5$};
  \node[sv] (#16) at (1.9,0) {$x_6$};  \node[sv] (#11) at (-0.42,0.95) {$x_1$};
  \draw[obj] (#14)--(#13)--(#12)--(#15)--(#16) (#11)--(#12);}
\newcommand{\sone}{\node[sa] (s1) at (-1.43,0.98) {$s_1$};}
\newcommand{\stwo}{\node[sa] (s2) at (1.43,0.98) {$s_2$};}
\newcommand{\sthree}{\node[sa] (s3) at (0,1.95) {$s_3$};}
\newcommand{\sfour}{\node[sa] (s4) at (0.55,1.0) {$s_4$};}
\newcommand{\arcsonetwo}{(s1) .. controls (-1.05,2.95) and (1.05,2.95) .. (s2)}

\title{Restoring sparsity in polynomial optimization}
\author{Lloren\c{c} Balada Gaggioli\thanks{Email: \texttt{llorenc.balada.gaggioli@fel.cvut.cz}}\\[10pt]
{\small Faculty of Electrical Engineering, Czech Technical University in Prague, Czechia}\\
{\small LAAS-CNRS, Universit\'e de Toulouse, France}}
\date{\today}

\begin{document}

\maketitle

\begin{abstract}
Many large polynomial optimization problems are sparse except for a few coupling constraints, such
as a normalization, a budget or a balance, that involve all the variables. A single such constraint
makes the sparse moment-SOS hierarchy as expensive as the dense one. One can restore sparsity by
splitting the constraints into short pieces with new variables, but how sparse the result is depends
on how the pieces are chosen, and no existing method comes with a guarantee on this. Using a simple
graph, the sparse part of the problem with one extra vertex for each coupling constraint, we bound
the achievable sparsity from both sides. No choice of new variables gives a smaller treewidth than
this graph, and our method, elimination-guided lifting, exceeds it by at most one per coupling
constraint. The lifted problem is equivalent to the original one and its sparse hierarchy converges.
On quadratic programs, power networks with over a thousand buses and quartic problems on the sphere,
the lifted relaxations are often exact and reach bounds that neither the original formulation nor the
Lagrangian relaxation can.
\end{abstract}

\section{Introduction}\label{sec:intro}

Polynomial optimization asks for the global minimum of a polynomial over a set described by
polynomial inequalities and equations. It covers nonconvex quadratic programs, combinatorial
problems with binary variables, optimal power flow and many models of physics, and it is NP-hard in
general. The moment-SOS hierarchy of Lasserre and Parrilo~\cite{Las01,Par03} attacks it with a
sequence of semidefinite programs of increasing order. Their values are lower bounds that increase
with the order and converge to the global minimum under mild conditions~\cite{Lau09,HKL20}, and in
practice the bound is often exact at a low order. The price is size. At order $r$, a problem with
$n$ variables needs a positive semidefinite matrix with $\binom{n+r}{r}$ rows, which is out of reach
for most problems with more than a few dozen variables.

The standard way around this is correlative sparsity~\cite{WKKM06,Las06}. One links two variables when they appear together in a term or in a
constraint, covers the resulting graph by small overlapping sets of variables arranged along a tree,
and uses one small matrix per set. The size of the largest set is governed by the treewidth of the
graph. When it is small, problems with thousands of variables become tractable, and the bounds still
converge~\cite{Las06,GNS07}. Together with term sparsity~\cite{TSSOS,CTSSOS,CSTSSOS}, it lets the
hierarchy handle large applications~\cite{MW23,ZFP21}. Correlative sparsity has a weak spot. Every constraint must fit inside one of the small sets, so a
single constraint over all variables makes the graph complete. Such coupling constraints are found
in many of the applications that motivate polynomial optimization. A budget limits the total of all
decisions in resource allocation and in finance. A balance between two parts of a network appears in
graph bisection~\cite{FJ97} and in the splitting of power grids into islands. A normalization fixes
the norm of a wave function or the total mass of a probability vector, while the interactions are
local along a chain or a lattice~\cite{Kev09}. Power system operators add constraints on the whole
network, such as a total reserve, to power flow models whose sparsity otherwise lets the hierarchy
find global optima on large networks~\cite{MH15,JM18}. In all these problems the rest of the
structure is as sparse as a chain or a network.

Several ways around coupling constraints have been proposed. The simplest is the Lagrangian
relaxation~\cite{Geo74,Fis81,Lem01}, which moves the coupling constraint into the objective with a
multiplier. It keeps the sparse structure and is cheap, but it sees the constraint only through one
number, and for nonconvex problems its bound can stay below the optimum at every order. Chen et
al.~\cite{CLMP20} add to the sparse relaxation one dense matrix of first-order moments over all
variables, through which distant variables can interact. They call problems of this kind nearly
sparse, and we call this relaxation the nearly sparse relaxation. Recent work on sparse copositive optimization imposes coupling constraints in a similar
way, through a few conditions on the moments~\cite{ZZNT26}. These relaxations keep the sparsity, but
they impose the coupling constraint only in a weakened form. Other related tools are decomposition
methods for conic and polynomial problems~\cite{SAV14,KPR10}, relaxations with different orders on
different sets~\cite{MH15,JM18} and sample-based sparse certificates~\cite{NR26}.

A different idea keeps the constraint exactly and adds new variables for partial sums of its terms.
For a constraint $m_1+m_2+\dots+m_p\ge0$ with terms $m_i$, the running sums
\begin{equation}\label{eq:running}
s_1=m_1+m_2,\qquad s_2=s_1+m_3,\qquad\dots,\qquad s_{p-2}=s_{p-3}+m_{p-1},\qquad s_{p-2}+m_p\ge0
\end{equation}
replace one long constraint by a chain of short ones, and the problem can become sparse again.
Variables of this kind appear in the conversion of sparse matrix inequalities of Kim et
al.~\cite{KKMY11}, in the decomposition of arrow-shaped matrix inequalities~\cite{Koc21,HTFMK25}, in
the transfer variables of Weisser for nearly sparse problems~\cite{Weisser18}, and in recent work of
Tang and Toh on sparse plus low-rank semidefinite programs~\cite{TT26}. The same device is classical
elsewhere, in cardinality encodings for satisfiability~\cite{Sin05,BB03}, in decompositions of
Bayesian networks with causal independence~\cite{ZP96,Rish99}, and in the splitting of dense rows
and columns in sparse linear algebra~\cite{Grc90,Van91,ST19}.

The difficulty is that the result depends on how the partial sums are arranged. Kim et al.\ observe
that a bad arrangement can put all new variables in one large clique and leave the choice
open~\cite[Remark~6.1]{KKMY11}, and Weisser shows that neither of the two natural arrangements is
better in general~\cite[Example~2.5.1]{Weisser18}. In constraint satisfaction, Samer and Szeider
split a variable that occurs in many constraints into copies. This is the same operation on the
incidence graph, with the roles of variables and constraints exchanged. They show that a careless
order makes the incidence treewidth unbounded~\cite[Proposition~2]{SS10a}. The only guarantee we know of is due to Tang
and Toh, for semidefinite programs with sparse plus low-rank data, where their reformulation adds at
most three units of treewidth per unit of rank of the low-rank part~\cite{TT26}. It concerns a
related setting and comes without a lower bound. So in polynomial optimization, the methods that keep
sparsity weaken the coupling constraint, and the methods that keep the constraint choose the new
variables without any guarantee on the sparsity they recover. For polynomial optimization it was not known how sparse a reformulation by partial sums can
be made, although analogous questions have been studied for constraint satisfaction~\cite{SS10a}, Bayesian
networks~\cite{Rish99} and encodings of cardinality constraints in satisfiability~\cite{BH25}.

The starting point of this work is the observation that whatever partial sums are chosen for a coupling constraint,
together they behave like a single extra vertex, its hub, joined to every variable of the
constraint. Take the graph of the problem without its coupling constraints and add one hub per
coupling constraint. This hub graph sets the cost of every reformulation that gives each coupling constraint its own
partial sums (Example~\ref{ex:spider} and Figure~\ref{fig:graphs}). Let $S$ be the set of coupling constraints and
$w^\star$ the smallest treewidth that a reformulation by partial sums can reach. We prove
\begin{equation}\label{eq:window-intro}
\tw(\text{hub graph})\ \le\ w^\star\ \le\ \tw(\text{hub graph})+|S|.
\end{equation}
The upper bound is achieved by our method, elimination-guided
lifting. It follows an elimination ordering of the hub graph, an order in which vertices are removed
one by one. The removed variables form connected groups. The
method keeps one partial sum per group, which plays the role of the hub for that group, and adds two
partial sums together only where two groups meet. Only there does the width grow. It returns,
together with the reformulation, an elimination ordering that certifies its width, and it runs in
almost linear time when the width or the number of coupling constraints is bounded. Finding an optimal ordering of the hub graph is NP-hard, but good
heuristics and exact methods for small widths exist. Both ends of the window are attained for a
single coupling constraint.

This is a guarantee in both directions, which no earlier construction offers. The lower bound holds
for every choice of partial sums, so the width of any lifting, ours or not, can be compared with it.
Our lifting is never more than one unit per coupling constraint above it, and for a single coupling
constraint it is optimal up to one unit. On all sixteen benchmarks of Section~\ref{sec:num-widths}
our width is at most one unit above the lower bound, and on $13$ of them it meets it. The lifted problem is equivalent to the original one, the coupling constraint is imposed exactly,
and the sparse hierarchy of the lifted problem converges to the global optimum. A problem with a normalization, a budget or a balance can thus be relaxed at almost the cost of the same problem
without it.

New variables are a common way to expose structure that the hierarchy can exploit. Intermediate
variables make low-rank polynomials sparse~\cite{BHK25}, lifting
variables expose the composition and tensor train structure of polynomials~\cite{BHK26}, variables
for a few linear forms carry hidden sparsity~\cite{Las22}, a linear change of variables can reveal
sparsity~\cite{KKT09}, and layer variables are standard in the
verification of neural networks~\cite{RSL18,LRC20,CLMP20}. Our liftings belong to this family. They
address a different source of density, and their width is bounded from above and below, with a gap
of at most one per coupling constraint.

The paper is organized as follows. Section~\ref{sec:fund} recalls the moment-SOS hierarchy,
correlative sparsity and treewidth, and introduces the hub graph and partial-sum liftings.
Section~\ref{sec:theory} proves the lower bound. Every lifting is at least as wide as the hub graph,
for any number of coupling constraints. Section~\ref{sec:method} presents elimination-guided lifting and proves that
it is at most one unit wider than the hub graph per coupling constraint.
Section~\ref{sec:limits} shows that both ends of the window are attained for one coupling constraint
and that finding an optimal lifting is NP-hard. Section~\ref{sec:relax} proves that the sparse hierarchy of the lifted problem
converges and explains how exactness is detected and minimizers are extracted. Section~\ref{sec:num}
measures the widths of our liftings on benchmark graphs and compares three relaxations on quadratic
programs with a budget, whose exact optima we compute with a global solver. Section~\ref{sec:apps}
applies the method to balanced cuts of power networks with up to $1354$ buses and to quartic
minimization on the sphere with hundreds of variables, and compares it with global solvers.
Section~\ref{sec:concl} concludes. Appendix~\ref{app:compare} compares the lifted relaxation with the
Lagrangian and nearly sparse relaxations, and Appendices~\ref{app:num} and~\ref{app:apps} give the
details of the experiments and applications.

\section{Background}\label{sec:fund}

\subsection{Polynomial optimization and the moment-SOS hierarchy}\label{sec:fund-sos}

We consider the polynomial optimization problem
\begin{equation}\label{eq:pop}
p^\star\ :=\ \min_{x\in\R^n}\ f(x)\quad\text{s.t.}\quad g_j(x)\ge0\ \ (j=1,\dots,m),\qquad
x\in[-1,1]^n,
\end{equation}
where $f,g_1,\dots,g_m$ are real polynomials in $x=(x_1,\dots,x_n)$. Equations $g(x)=0$ are also
allowed. A polynomial is a finite sum of \emph{terms} $c_\alpha x^\alpha$ with $c_\alpha\neq0$, where
$x^\alpha=x_1^{\alpha_1}\cdots x_n^{\alpha_n}$, and we write $\vars(p)$ for the set of variables
that appear in $p$. The box is no restriction when every variable has known bounds
$\ell_i\le x_i\le u_i$, since an affine change of each variable maps $[\ell_i,u_i]$ onto $[-1,1]$
without changing the degrees or the variables that appear together. We describe the box by the $n$
constraints $g_{m+i}:=1-x_i^2\ge0$, one per variable, and we write $K$ for the feasible set.
Section~\ref{sec:relax} explains why one constraint per variable, rather than one ball constraint on
all of them, matters for sparse relaxations.

Polynomial optimization can be studied from two dual points of view, through moments of measures and
through sums of squares~\cite{Las01,Par03,Lau09,HKL20}. On the moment side, a sequence
$y=(y_\alpha)_{\alpha\in\N^n}$ defines the linear functional
$L_y(p):=\sum_\alpha c_\alpha y_\alpha$ on polynomials $p=\sum_\alpha c_\alpha x^\alpha$. If $y$
holds the moments $y_\alpha=\int x^\alpha\,d\mu$ of a probability measure $\mu$ on $K$, then
$L_y(p)=\int p\,d\mu$. The \emph{moment matrix} of order $r$ is indexed by the monomials of degree at
most $r$ and has the entries $M_r(y)_{\beta,\gamma}:=y_{\beta+\gamma}$. The \emph{localizing matrix}
of a polynomial $g$ has the entries $M_r(g\,y)_{\beta,\gamma}:=L_y(g\,x^{\beta+\gamma})$. For the
moments of a measure on $K$ both matrices are positive semidefinite, since $c^\top M_r(y)c=\int
q^2\,d\mu$ and $c^\top M_r(g\,y)c=\int g\,q^2\,d\mu$ for the polynomial $q$ with coefficient vector
$c$. The \emph{moment relaxation} of order $r$ keeps these conditions and forgets the measure,
\begin{equation}\label{eq:mom}
p_r\ :=\ \min_y\ L_y(f)\quad\text{s.t.}\quad y_0=1,\quad M_r(y)\succeq0,\quad
M_{r-d_j}(g_j\,y)\succeq0\ \ (j=1,\dots,m+n),
\end{equation}
where $d_j:=\lceil\deg g_j/2\rceil$, and $r$ is large enough that $2r\ge\deg f$ and $r\ge d_j$ for
all $j$. An equation $g=0$ enters through the linear conditions $L_y(g\,x^\alpha)=0$ for all
monomials with $|\alpha|\le 2r-\deg g$. The Dirac measure at a minimizer gives a feasible $y$, so $p_r\le p^\star$.

On the dual side, a polynomial $\sigma$ is a \emph{sum of squares} (SOS) if
$\sigma=\sum_kq_k^2$ for some polynomials $q_k$. An SOS polynomial is nonnegative, and a polynomial
$\sigma$ of degree at most $2r$ is SOS if and only if $\sigma(x)=v_r(x)^\top Xv_r(x)$ for a positive
semidefinite \emph{Gram matrix} $X$, where $v_r(x)$ is the vector of monomials of degree at most $r$.
The \emph{SOS relaxation} of order $r$ looks for the supremum of the $\gamma$ such that $f-\gamma$ has
a certificate of nonnegativity on $K$,
\begin{equation}\label{eq:sos}
\sup\ \gamma\quad\text{s.t.}\quad f-\gamma=\sigma_0+\sum_{j=1}^{m+n}\sigma_jg_j,\qquad
\sigma_0,\dots,\sigma_{m+n}\ \text{SOS},\quad\deg\sigma_0\le2r,\quad\deg(\sigma_jg_j)\le2r .
\end{equation}
Every summand is nonnegative on $K$, so $f\ge\gamma$ there. An equation $g=0$ enters with an
arbitrary polynomial multiplier $\eta$ satisfying $\deg(\eta g)\le2r$ instead of an SOS one.
Problems~\eqref{eq:mom} and~\eqref{eq:sos} are dual semidefinite programs. The Gram matrices of the
multipliers correspond to the moment and localizing matrices, and the value of~\eqref{eq:sos} never
exceeds $p_r$.

The bounds increase with the order, $p_r\le p_{r+1}\le p^\star$ for every admissible order $r$. The \emph{quadratic module}
generated by the constraints is the set of polynomials $\sigma_0+\sum_j\sigma_jg_j$ with SOS
$\sigma_j$, and it is \emph{Archimedean} if it contains $\Lambda-\sum_ix_i^2$ for some number $\Lambda$. Summing the box constraints of a set $C$ of variables gives
\begin{equation}\label{eq:ball}
\sum_{v\in C}(1-v^2)\ =\ |C|-\sum_{v\in C}v^2 ,
\end{equation}
a ball constraint on the variables of $C$. With $C=\{x_1,\dots,x_n\}$ this makes the quadratic module
generated by the constraints Archimedean, and Putinar's Positivstellensatz~\cite{Put93} then
gives $p_r\to p^\star$~\cite{Las01}. The convergence is finite under standard optimality conditions
at the minimizers~\cite{Nie14}, and exactness can be detected on the moment side. If an optimal $y$
of~\eqref{eq:mom} has a \emph{flat truncation}, that is, $\operatorname{rank}M_t(y)=
\operatorname{rank}M_{t-d}(y)$ for some $t$ with $\max(d,\lceil\deg f/2\rceil)\le t\le r$, where $d=\max_jd_j$, then $p_r=p^\star$, and the
global minimizers can be extracted from the moments by linear algebra~\cite{HL05,Nie13}. In the
simplest case $M_t(y)$ has rank one, and the moments of degree one are a global minimizer.

These programs grow quickly. The vector $v_r(x)$ has $\binom{n+r}{r}$ entries, so at order $r=2$ a
problem with $100$ variables already needs a positive semidefinite matrix with $5151$ rows, which is
beyond standard interior-point solvers.

\subsection{Correlative sparsity and treewidth}\label{sec:fund-tw}

All graphs in this work are finite, simple and undirected. A \emph{clique} is a set of pairwise adjacent
vertices. To avoid confusion with the vertices of a graph, the vertices of a tree are called
\emph{nodes}.

\begin{definition}[Treewidth]\label{def:tw}
A \emph{tree decomposition} of a graph $G=(V,E)$ is a tree whose nodes $t$ carry subsets
$B_t\subseteq V$, called \emph{bags}, such that every vertex lies in some bag, both ends of every
edge lie in some common bag, and for every vertex $v$ the nodes whose bags contain $v$ form a
subtree. Its \emph{width} is the size of its largest bag minus one. The \emph{treewidth} $\tw(G)$ is
the least width of a tree decomposition of $G$.
\end{definition}

Treewidth measures how far a graph is from a tree. A tree with at least one edge has treewidth $1$, a
cycle has treewidth $2$, and the complete graph on $n$ vertices has treewidth $n-1$.

\begin{definition}[Correlative graph]\label{def:corr}
The \emph{correlative graph} $G$ of~\eqref{eq:pop} has the variables $x_1,\dots,x_n$ as vertices and
links two variables if they appear together in a term of $f$ or in a common constraint
$g_j$~\cite{WKKM06}. The \emph{width} of~\eqref{eq:pop} is $\tw(G)$.
\end{definition}

The \emph{sparse moment-SOS hierarchy}~\cite{WKKM06,Las06} starts from a tree decomposition of $G$
with bags $C_1,\dots,C_L$. Each constraint $g_j$ with $j\le m$ is assigned to a bag $C_{k(j)}$ that
contains $\vars(g_j)$. Such a bag exists, because the variables of $g_j$ form a clique of $G$, and
every clique lies inside some bag of any tree decomposition. Each bag also carries the box
constraints $1-x_i^2\ge0$ of all its variables. On the moment side, the single moment matrix is replaced by one
moment matrix per bag,
\begin{equation}\label{eq:sparse-mom}
\begin{aligned}
\min_y\ L_y(f)\quad\text{s.t.}\quad &y_0=1,\qquad M_r(y;C_k)\succeq0\ \ (k=1,\dots,L),\\
&M_{r-1}\bigl((1-x_i^2)\,y;C_k\bigr)\succeq0\ \ (x_i\in C_k,\ k=1,\dots,L),\\
&M_{r-d_j}(g_j\,y;C_{k(j)})\succeq0\ \ (j=1,\dots,m),
\end{aligned}
\end{equation}
where $M_r(y;C)$ and $M_r(g\,y;C)$ keep only the rows and columns indexed by monomials in the
variables of $C$. An equation $g=0$ assigned to $C_k$ enters through $L_y(g\,x^\alpha)=0$ for all
monomials $x^\alpha$ in the variables of $C_k$ with $|\alpha|\le 2r-\deg g$. On the SOS side, each multiplier becomes a sum of SOS polynomials in the variables
of single bags. With a decomposition of width $\tw(G)$, the largest semidefinite block has at most
$\binom{\tw(G)+1+r}{r}$ rows instead of $\binom{n+r}{r}$. Under mild conditions, recalled in
Section~\ref{sec:relax}, the bounds still converge to $p^\star$~\cite{Las06,GNS07}. For $n=100$ and
$r=2$, reducing the width from $99$ to $4$ shrinks the largest block from $5151$ to $21$ rows.
We refer to~\cite{FKMN01,VA15,ZFP21} for chordal decompositions in semidefinite programming,
to~\cite{TSSOS,CTSSOS,CSTSSOS} for the combination with term sparsity, and to~\cite{MW23} for a
survey.

We use two standard tools, minors and elimination orderings. A graph $H$ is a \emph{minor} of $G$ if
$H$ arises from a subgraph of $G$ by contracting disjoint connected sets of vertices into single
vertices.

\begin{theorem}[\cite{robertson1986graph,Bod98}]\label{thm:minor}
If $H$ is a minor of $G$, then $\tw(H)\le\tw(G)$.
\end{theorem}

The second operation is elimination, which is how tree decompositions are computed and certified in
practice, as in sparse Cholesky factorization~\cite{RTL76,VA15}.

\begin{definition}[Elimination ordering]\label{def:elim}
To \emph{eliminate} a vertex $v$ of a graph, make its remaining neighbors pairwise adjacent and then
delete $v$. The new edges are called \emph{fill edges}. The \emph{bag} of $v$ is the set formed by
$v$ and its neighbors at the moment it is eliminated. An \emph{elimination ordering} eliminates all
vertices one after the other, and its \emph{width} is the size of its largest bag minus one.
\end{definition}

\begin{lemma}[\cite{RTL76,Bod98}]\label{lem:elim}
The bags of an elimination ordering of $G$ are the bags of a tree decomposition of $G$, and
$\tw(G)$ is the least width of an elimination ordering. Moreover, after a set $X$ of vertices has
been eliminated, two remaining vertices are adjacent if and only if $G$ contains a path between them
all of whose inner vertices lie in $X$. In particular, the bag of $v$ consists of $v$ and of the
vertices eliminated after $v$ that can be reached from $v$ by a path whose inner vertices are all
eliminated before $v$.
\end{lemma}

The second part of the lemma lets us read the bags of an ordering directly in $G$, without
performing the eliminations. We use it throughout Section~\ref{sec:method}.

\subsection{Coupling constraints, the core graph and the hub graph}\label{sec:fund-hub}

A constraint with many variables, such as a budget $\sum_ia_ix_i\le b$, makes all its variables
pairwise adjacent in $G$. A single such constraint over all variables makes $G$ complete, however
sparse the rest of the problem is. We collect these constraints in a set $S$ and separate them from
the sparse part.

\begin{definition}[Core graph and hub graph]\label{def:hub}
Let $S$ be a set of constraints of~\eqref{eq:pop}, which we call \emph{coupling constraints}, and
write $h$ for an element of $S$. An equation $h=0$ or a two-sided constraint $\ell_h\le h\le u_h$ counts as
one element of $S$. The \emph{core graph} $\Gc$ has the variables as vertices and links two variables
if they appear together in a term of $f$, in a constraint outside $S$, or in a single term of some
$h\in S$. The \emph{hub graph} $\Hub$ is obtained from $\Gc$ by adding, for every $h\in S$, a new
vertex $z_h$, the \emph{hub} of $h$, adjacent to every variable of $h$.
\end{definition}

The core graph keeps exactly the links that no reformulation by partial sums can remove. The
variables of one term of $h$ are multiplied together, so they must stay together. Two different
terms of $h$, however, need not meet. For a linear constraint $\sum_ia_ix_i$ every term has a single
variable and adds no edge to $\Gc$. The hub stands for all partial sums of $h$ at once, as the next
sections make precise.

\begin{assumption}\label{ass:main}
Every variable has known bounds, so that the problem has the form~\eqref{eq:pop} after an affine
change of variables. Every coupling constraint $h\in S$ is a nonzero real polynomial, written as the
sum of its terms, and enters the problem as $h\ge0$, as $h=0$, or as $\ell_h\le h\le u_h$ with
constants $\ell_h<u_h$.
\end{assumption}

Nothing else is assumed. A coupling constraint may be nonlinear, nonconvex and of any degree. The
bounds give every partial sum an interval of values and make the sparse hierarchy converge
(Theorem~\ref{thm:conv}). The width results of Sections~\ref{sec:theory}, \ref{sec:method}
and~\ref{sec:limits} do not use the variable bounds and hold for every nonzero polynomial $h$.

A lifting pays off when every term of $h$ involves few variables, since the variables of a term
stay linked. This covers linear constraints, separable constraints $\sum_i\phi_i(x_i)$ such as the
sphere $\sum_ix_i^2=1$, and sums of products $\sum_{ij\in E}c_{ij}x_ix_j$ along the edges of the core
graph. A constraint such as $\phi(\sum_ia_ix_i)\ge0$, with $\phi$ a nonlinear polynomial, has terms
with many variables once expanded. One new variable $\zeta$ for the inner sum brings it into the form
above, as the linear coupling constraint $\zeta=\sum_ia_ix_i$ together with $\phi(\zeta)\ge0$.

\begin{figure}[ht]\centering
\begin{tikzpicture}[scale=0.84]
  \begin{scope}
    \spider{a}
    \draw[con] (a4) to[bend right=35] (a2) (a3) to[bend right=35] (a5)
                    (a2) to[bend right=35] (a6) (a4) to[bend right=42] (a5)
                    (a3) to[bend right=42] (a6) (a4) to[bend right=48] (a6);
    \draw[con] (a1)--(a3) (a1)--(a4) (a1)--(a5) (a1)--(a6);
    \node[font=\small] at (0,-1.95) {(a) correlative, width $5$};
  \end{scope}
  \begin{scope}[xshift=5.0cm]
    \spider{b}
    \node[font=\small] at (0,-1.95) {(b) core, width $1$};
  \end{scope}
  \begin{scope}[xshift=10.0cm]
    \spider{c}
    \node[sz] (z) at (0,-1.2) {$z$};
    \foreach \i in {2,...,6} \draw[con] (z)--(c\i);
    \draw[con] (z) .. controls (-3.2,-1.2) and (-2.3,1.5) .. (c1);
    \node[font=\small] at (0,-1.95) {(c) hub, width $2$};
  \end{scope}
  \begin{scope}[xshift=15.0cm]
    \spider{d}
    \sone\stwo\sthree\sfour
    \draw[lift] (s1)--(d3) (s1)--(d4) (s2)--(d5) (s2)--(d6) (s3)--(s1) (s3)--(s2) \arcsonetwo
                (s4)--(s3) (s4)--(d1) (s3)--(d1) (s4)--(d2);
    \node[font=\small] at (0,-1.95) {(d) lifted, width $3$};
  \end{scope}
\end{tikzpicture}
\caption{The four graphs of the spider. Blue lines come from the objective, dashed red lines from the
budget and orange lines from the lifting. The diamond $z$ is the hub and the squares are partial sums.}
\label{fig:graphs}
\end{figure}
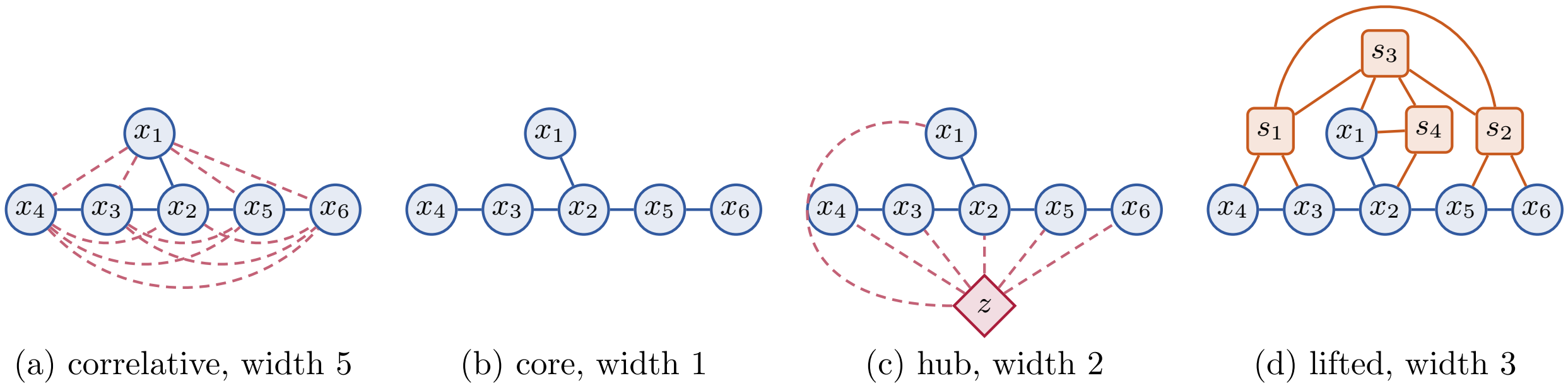

\begin{example}[The spider]\label{ex:spider}
Our running example is a tree with center $x_2$ and three legs, $(x_3,x_4)$, $(x_5,x_6)$ and $(x_1)$,
and a single budget,
\begin{equation}\label{eq:spider}
\min\ x_1x_2+x_2x_3+x_3x_4+x_2x_5+x_5x_6\quad\text{s.t.}\quad h(x)=x_1+x_2+\dots+x_6\ge0,
\qquad x\in[-1,1]^6 .
\end{equation}
Its graphs are drawn in Figure~\ref{fig:graphs}. The budget makes the correlative graph complete, of
width $5$. The core graph is the tree of the objective, of width $1$, and the hub graph has width
$2$. The reformulation
\begin{equation}\label{eq:spiderlift}
s_1=x_3+x_4,\quad s_2=x_5+x_6,\quad s_3=s_1+s_2,\quad s_4=s_3+x_1,\qquad s_4+x_2\ge0
\end{equation}
is equivalent to~\eqref{eq:spider} and has width $3$. We prove in Theorem~\ref{thm:trees} that no
lifting does better.
\end{example}

\subsection{Partial-sum liftings}\label{sec:lifts}

The budget of the spider makes $G$ complete only because all its terms are added in one constraint.
A partial-sum lifting adds them a few at a time along a tree and imposes the constraint only once, at
the root. In a tree rooted at a node $\rho$, the \emph{parent} of a node $t\neq\rho$ is the next node
on the path from $t$ to $\rho$, $t$ is a \emph{child} of its parent, and the \emph{subtree} of $t$
consists of $t$ and of all nodes whose path to $\rho$ passes through $t$.

\begin{definition}[Partial-sum lifting]\label{def:lift}
A \emph{summation tree} for a nonzero constraint $h$ is a rooted tree $\cT$ with at least two nodes,
together with a placement of each term of $h$ at one node such that every node without children
carries at least one term. We write $h_t$ for the sum of the terms placed at $t$, so that $h=\sum_th_t$. Each node
$t\neq\rho$ carries a new variable $s_t$, its \emph{partial sum}. The \emph{lifting} of $h\ge0$
along $\cT$ replaces this constraint by the node equations and the root constraint
\begin{equation}\label{eq:lift}
s_t=h_t+\sum_{c\text{ child of }t}s_c\quad(t\neq\rho),\qquad
R_h:=h_\rho+\sum_{c\text{ child of }\rho}s_c\ge0 .
\end{equation}
A \emph{lifting of $S$} lifts every $h\in S$ along its own summation tree $\cT_h$, with distinct new
variables, and keeps the objective and all other constraints. The result is the \emph{lifted
problem}.
\end{definition}

From the leaves upwards, the node equations force every $s_t$ to equal the sum of the terms placed in
the subtree of $t$. The running sums~\eqref{eq:running} correspond to a summation tree that is a
path. In the lifting~\eqref{eq:spiderlift} of the
spider, the root carries $x_2$, its child carries $x_1$ and has the partial sum $s_4$, and below it
$s_3=s_1+s_2$ joins the two legs.

Each partial sum is bounded. Since every node without children carries a term, every subtree contains
one. A term $c_\alpha x^\alpha$ lies in $[-|c_\alpha|,|c_\alpha|]$ on the
box, so $s_t$ lies in the interval $[\ell_t,u_t]$, where $u_t=-\ell_t$ is the sum of the
$|c_\alpha|$ over the terms placed in the subtree of $t$. We call an interval valid if it contains the value of $s_t$ at every feasible point
of~\eqref{eq:pop}. Tighter valid intervals $[\ell_t,u_t]$ with $\ell_t<u_t$ may be used when they are
known, such as $[0,1]$ for the sums
of squares of Section~\ref{sec:app-dnls}. These bounds are redundant for the
lifted problem, but its sparse relaxation needs them (Section~\ref{sec:relax}). We add them as
constraints and write
\begin{equation}\label{eq:rescale}
s_t=\delta_t\tilde s_t+\beta_t,\qquad \delta_t:=\tfrac12(u_t-\ell_t)>0,\quad \beta_t:=\tfrac12(u_t+\ell_t),
\qquad \tilde s_t\in[-1,1],
\end{equation}
so that the lifted problem has the form~\eqref{eq:pop} again, in the variables $x$ and $\tilde s$
(with $\beta_t=0$ for the symmetric interval above). Because $\delta_t>0$, this change keeps the
variables of every node equation and the degrees of all constraints.

\begin{proposition}[Exactness]\label{prop:exact}
A point $x$ is feasible for~\eqref{eq:pop} if and only if $(x,s)$ is feasible for the lifted problem
for some $s$, and this $s$ is then unique. In particular, both problems have the same optimal value.
\end{proposition}
\begin{proof}
The node equations hold if and only if every $s_t$ equals the sum of the terms placed in the subtree
of $t$. For a feasible $x$ these values lie in their valid intervals, and the root constraint then reads
$h(x)\ge0$. Conversely, if $(x,s)$ is feasible for the lifted problem, then $h(x)\ge0$ and the other
constraints of~\eqref{eq:pop} are unchanged, so $x$ is feasible.
\end{proof}

\begin{remark}[Equations and two-sided constraints]\label{rem:forms}
For an equation $h=0$ or a two-sided constraint $\ell_h\le h\le u_h$, only the root constraint changes, so
one summation tree serves both sides. The transfer variables of~\cite{KKMY11,Weisser18} write each
node as an inequality $h_t+\sum_cs_c\ge s_t$ instead. This gives the same lifted graph, but it needs
one tree for each side of a two-sided constraint. Its relaxation bounds are also never better than
those of the equation form, because every certificate for the inequality form is also one for the
equation form. The inequality form is still exact. The sum of the node inequalities gives $h\ge R_h$, and the
exact partial sums satisfy all of them. Only the uniqueness of $s$ in Proposition~\ref{prop:exact} is lost, and
Theorem~\ref{thm:conv} holds with these inequalities in place of the node equations.
\end{remark}

The width of a lifting determines the cost of its sparse relaxation. It is the quantity that the rest
of the paper bounds.

\begin{definition}[Lifted graph and lifted width]\label{def:liftwidth}
The \emph{lifted graph} $\GL$ of a lifting of $S$ is the correlative graph of the lifted problem. Its
vertices are the variables $x_1,\dots,x_n$ and the partial sums of all summation trees. The
\emph{width of the lifting} is $\tw(\GL)$, and the \emph{optimal lifted width} of $S$ is
\[
\wopt(S)\ :=\ \min\bigl\{\tw(\GL)\ :\ \GL\text{ is the lifted graph of a lifting of }S\bigr\}.
\]
\end{definition}

Besides $S$, the value $\wopt(S)$ depends on the objective and on the other constraints through the
core graph. The sparse relaxation of an optimal lifting uses blocks with at most
$\binom{\wopt(S)+1+r}{r}$ rows, while the original problem needs $\binom{n+r}{r}$ as soon as a
coupling constraint involves all variables.

\begin{lemma}[The lifted graph]\label{lem:liftgraph}
The lifted graph $\GL$ consists of $\Gc$ together with, for every node $t$ of every summation tree, a clique on the
variables of $h_t$, the partial sum $s_t$ (if $t\neq\rho$) and the partial sums of the children of
$t$. We call this set the \emph{clique of $t$}.
\end{lemma}
\begin{proof}
The constraint of the node $t$ in~\eqref{eq:lift} involves exactly the variables of the clique of
$t$. The objective and the constraints outside $S$ give the same edges in $\GL$ as in $\Gc$. Each
term of $h\in S$ is placed at some node, so the edges of $\Gc$ that come from this term lie in the
clique of that node.
\end{proof}

\section{Lower bound on the width}\label{sec:theory}

We start with the lower end of the window. Whatever summation trees are chosen, a coupling
constraint costs at least as much as its hub.

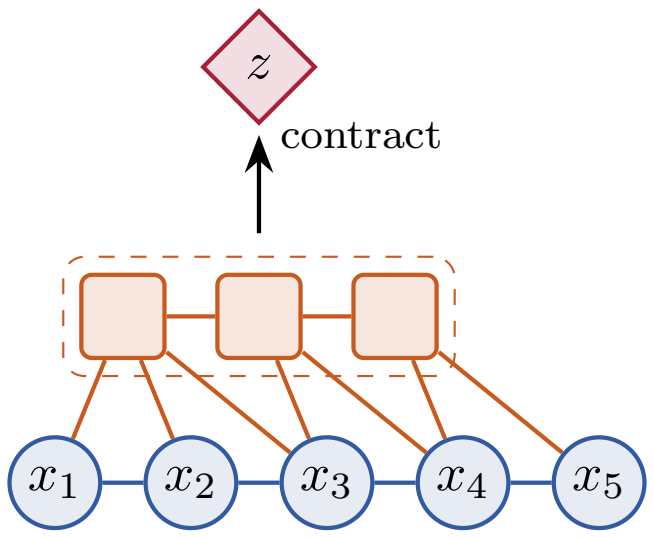
\begin{figure}[ht]\centering
\begin{tikzpicture}
  \foreach \i in {1,...,5} \node[var] (x\i) at (\i*0.9,0) {$x_{\i}$};
  \foreach \i [evaluate=\i as \j using int(\i+1)] in {1,...,4} \draw[obj] (x\i)--(x\j);
  \node[aux] (s1) at (1.35,1.1) {}; \node[aux] (s2) at (2.25,1.1) {}; \node[aux] (s3) at (3.15,1.1) {};
  \draw[lift] (s1)--(x1) (s1)--(x2) (s1)--(x3) (s2)--(s1) (s2)--(x3) (s2)--(x4) (s3)--(s2)
              (s3)--(x4) (s3)--(x5);
  \node[draw=auxc,dashed,rounded corners,fit=(s1)(s3),inner sep=3pt] {};
  \draw[-{Stealth[length=2.5mm]},thick] (2.25,1.65)--(2.25,2.3) node[right,font=\scriptsize]{contract};
  \node[hub] (z) at (2.25,2.75) {$z$};
\end{tikzpicture}
\caption{Contracting the partial sums of a lifting (squares) into one vertex gives the hub $z$.}
\label{fig:proof}
\end{figure}

\begin{theorem}[Hub bound]\label{thm:lower}
For every set $S$ of coupling constraints, every lifting of $S$ has width at least $\tw(\Hub)$, that
is,
\[
\tw(\Hub)\ \le\ \wopt(S).
\]
\end{theorem}
\begin{proof}
Fix a lifting and a constraint $h\in S$, and let $Z_h$ be the set of its partial sums. We use the
cliques of Lemma~\ref{lem:liftgraph}. The set $Z_h$ induces a connected subgraph of $\GL$, since the
partial sum of a node and the partial sum of its parent lie in the clique of the parent, and the
partial sums of the children of the root lie in the clique of the root. In addition, every variable
of $h$ is adjacent to a vertex of $Z_h$. The variable appears in a term placed at some node $t$, and
the clique of $t$ contains a partial sum, namely $s_t$ if $t\neq\rho$, or the partial sum of a child
if $t=\rho$. Contract each of the $|S|$ disjoint connected sets $Z_h$ into a single vertex
(Figure~\ref{fig:proof}). Since $\GL$ contains $\Gc$, the result contains $\Hub$ as a subgraph, with
$Z_h$ in the role of $z_h$. So $\Hub$ is a minor of $\GL$, and $\tw(\Hub)\le\tw(\GL)$ by
Theorem~\ref{thm:minor}.
\end{proof}

The bound depends only on the core graph and on the variables of each coupling constraint, not on
the number of terms or on the degrees. It is easy to
evaluate when a constraint involves all variables, because its hub is then adjacent to every vertex
of $\Gc$. Let $\Gamma$ be a graph on $n$ vertices, and let $\Gamma^{+q}$ denote $\Gamma$ with $q$
new pairwise non-adjacent vertices, each adjacent to every vertex of $\Gamma$. The join formula of
Bodlaender and M\"ohring~\cite{BM93} gives
\begin{equation}\label{eq:apex}
\tw(\Gamma^{+q})=\min\bigl(n,\ \tw(\Gamma)+q\bigr).
\end{equation}
So $q$ coupling constraints over all variables cost at least $\min(n,\tw(\Gc)+q)$, and a single one
raises the width to at least $\tw(\Gc)+1$.

\section{Upper bound by elimination-guided lifting}\label{sec:method}

\tikzset{
  gone/.style={sv,draw=varc!35,fill=varc!4,text=black!40},
  piece/.style={draw=black!30,dashed,fill=black!6},
  fillE/.style={draw=bagc,thick,densely dotted},
  halo/.style={circle,draw=bagc,line width=1.3pt,minimum size=7.4mm,inner sep=0pt},
  haloX/.style={halo,draw=hubc},
}
\newcommand{\spiderS}[7]{%
  \node[#2] (#14) at (-1.9,0) {$x_4$}; \node[#3] (#13) at (-0.95,0) {$x_3$};
  \node[#4] (#12) at (0,0) {$x_2$};    \node[#5] (#15) at (0.95,0) {$x_5$};
  \node[#6] (#16) at (1.9,0) {$x_6$};  \node[#7] (#11) at (-0.42,0.95) {$x_1$};
  \draw[obj,draw=varc!35] (#14)--(#13)--(#12)--(#15)--(#16) (#11)--(#12);}
\newcommand{\legA}{\draw[piece] (-1.42,0) ellipse (0.86 and 0.4);}
\newcommand{\legB}{\draw[piece] (1.42,0) ellipse (0.86 and 0.4);}
\newcommand{\legC}{\draw[piece] (-0.42,0.95) circle (0.38);}
\newcommand{\zxone}[3]{\draw[#3] (#1) .. controls (0.8,-0.45) and (0.6,1.3) .. (#2);}

Now we show how a good elimination ordering of the hub graph can be turned into a lifting that is at most one unit
wider per coupling constraint.
Throughout this section, $\pi=(v_1,\dots,v_{n+|S|})$ is an elimination ordering of $\Hub$ of width
$w$. It eliminates the $n$ variables and the $|S|$ hubs.

The simplest idea is to add the terms of $h$ with one running sum, in the order in which $\pi$
eliminates their variables. This fails on branched problems. On the spider, a good ordering
eliminates the leg $x_4,x_3$ and then jumps to the leg $x_6,x_5$. These two legs are only connected
through $x_2$. A single running sum would link them directly, before $x_2$ is reached, and the bags
would grow. The remedy is to split the hub. While $\pi$ runs on $\Hub$, the vertices eliminated so
far form connected groups, which we call pieces, and $z_h$ is adjacent to every piece that contains a
variable of $h$. In the lifted graph we replace $z_h$ by one partial sum per piece, the sum of the
terms of $h$ that the piece has collected so far. Seen from its piece, this partial sum plays the
role of the hub, so the bags have the same size in both graphs. When pieces meet, their partial sums
are added, and only these additions cost extra width. We call this construction \emph{elimination-guided lifting}.

\subsection{Pieces and their partial sums}

We look at $\pi$ at the moment just before $v_i$ is eliminated. The vertices $v_1,\dots,v_{i-1}$ are
then called \emph{eliminated}, and $v_i,\dots,v_{n+|S|}$ \emph{remaining}.

\begin{definition}[Pieces]\label{def:pieces}
A \emph{piece} is a connected component of the subgraph of $\Hub$ induced by the eliminated vertices.
The \emph{boundary} $B_P$ of a piece $P$ is the set of remaining vertices adjacent to some vertex of
$P$, and $P$ is \emph{adjacent} to a remaining vertex $v$ if $v\in B_P$. A coupling constraint $h$ is
\emph{open} while its hub $z_h$ is remaining, and \emph{closed} once $z_h$ is eliminated. The
\emph{first variable} of a nonconstant term is the variable of the term that comes first in $\pi$, and a piece
$P$ \emph{carries} an open constraint $h$ if some term of $h$ has its first variable in $P$.
\end{definition}

For every piece $P$ and every open constraint $h$ that $P$ carries, Algorithm~\ref{alg:follow} below
keeps one new variable $s_{P,h}$, the \emph{partial sum of $h$ on $P$}. It stands for the sum of the
terms of $h$ whose first variable lies in $P$. A piece that carries $h$
contains a variable of $h$, which is adjacent to $z_h$ in $\Hub$, so
\begin{equation}\label{eq:carry}
\text{if a piece $P$ carries an open constraint $h$, then } z_h\in B_P .
\end{equation}
The pieces control the bags of $\pi$ through the following classical facts~\cite{RTL76}, which we
prove in the form that we need.

\begin{lemma}[Pieces and bags]\label{lem:pieces}
Just before the elimination of $v_i$, the bag of $v_i$ in $\Hub$ consists of $v_i$, of the remaining
neighbors of $v_i$, and of the boundaries of all pieces adjacent to $v_i$. If $u$ is the last vertex
of a piece $P$ in $\pi$, then the bag of $u$ in $\Hub$ is $\{u\}\cup B_P$. In particular, every
piece satisfies $|B_P|\le w$.
\end{lemma}
\begin{proof}
By Lemma~\ref{lem:elim}, the bag of $v_i$ consists of $v_i$ and of the remaining vertices $y$ that are
joined to $v_i$ by a path whose inner vertices are eliminated. If such a path has no inner vertex,
$y$ is a remaining neighbor of $v_i$. Otherwise its inner vertices form a connected set of eliminated
vertices, so they lie in a single piece $P$, which is adjacent to $v_i$ and to $y$, and $y\in B_P$.
Conversely, if $P$ is adjacent to $v_i$ and $y\in B_P$, then $v_i$ and $y$ both have a neighbor in
$P$, and since $P$ is connected they are joined by a path through $P$.

For the second statement, the vertices eliminated before $u$ that can be reached from $u$ through
vertices eliminated before $u$ belong to the piece of $u$, which is $P$. Since $P$ is connected,
Lemma~\ref{lem:elim} shows that the bag of $u$ consists of $u$ and of the vertices eliminated after
$u$ that are adjacent to $P$. Such a vertex is remaining at step $i$, for otherwise it would be an
eliminated vertex adjacent to $P$, hence a vertex of $P$ eliminated after $u$. So the bag of $u$ is
$\{u\}\cup B_P$, and since $\pi$ has width $w$, $|B_P|\le w$.
\end{proof}

\subsection{The algorithm}

Algorithm~\ref{alg:follow} treats the vertices of $\pi$ one at a time. At step $i$ it unites
$v=v_i$ and the pieces $P_1,\dots,P_q$ adjacent to $v$ into one new piece, and it computes the
partial sums of the new piece in \emph{accumulators}. For every open constraint $h$ the accumulator
$a_h$ is the partial sum of $h$ collected so far during the step, and it starts empty. Each
operation below that creates a node adds it to the summation tree of $h$, and we write ``node $s=a+b$'' for a new node
whose partial sum is a new variable $s$ and whose node equation is $s=a+b$.

\begin{algorithm}[h!]
\caption{Elimination-guided lifting along an ordering $\pi$ of $\Hub$}\label{alg:follow}
\begin{algorithmic}[1]
\Require an elimination ordering $\pi=(v_1,\dots,v_{n+|S|})$ of $\Hub$
\Ensure a summation tree $\cT_h$ for each $h\in S$, and an elimination ordering $\pi'$ of $\GL$
\For{$i=1,\dots,n+|S|$}
  \State $v\gets v_i$, \ $P_1,\dots,P_q\gets$ the pieces adjacent to $v$ in $\Hub$
  \State $a_h\gets$ empty for every open $h$
  \For{$j=1,\dots,q$} \Comment{merge}
    \For{every $h$ carried by $P_j$}
      \If{$a_h$ is empty}
        \State $a_h\gets s_{P_j,h}$
      \Else
        \State add the node $s=a_h+s_{P_j,h}$, append $s_{P_j,h}$ and then $a_h$ to $\pi'$,
          $a_h\gets s$
      \EndIf
    \EndFor
  \EndFor
  \If{$v$ is a variable} \Comment{absorb}
    \For{every open $h$ with terms whose first variable is $v$, of sum $m_h$}
      \State add the node $s=a_h+m_h$ (or $s=m_h$ if $a_h$ is empty), append $a_h$ to $\pi'$ if it
        is not empty, $a_h\gets s$
    \EndFor
    \State append $v$ to $\pi'$
  \Else\ ($v=z_h$) \Comment{close}
    \State $\bar m_h\gets$ the constant term of $h$ plus its terms with no eliminated variable
    \State add the root $a_h+\bar m_h\ge0$ and append $a_h$ to $\pi'$ (if $a_h$ is empty, add the
      nodes $s=\bar m_h$ and $s\ge0$, and append $s$)
    \State mark $h$ closed
  \EndIf
  \State $P\gets\{v\}\cup P_1\cup\dots\cup P_q$, and $s_{P,h}\gets a_h$ for every open $h$ with
    $a_h$ not empty \Comment{unite}
\EndFor
\end{algorithmic}
\end{algorithm}

A step has three phases. It first \emph{merges} the pieces. For each piece $P_j$ and each constraint
$h$ carried by $P_j$, the accumulator $a_h$ becomes $s_{P_j,h}$ if it is empty, and otherwise the
node $s=a_h+s_{P_j,h}$ is created and $s$ becomes the new accumulator. The step then \emph{absorbs}
or \emph{closes}. If $v$ is a variable, let $m_h$ be the sum of the terms of $h$ whose first variable
is $v$, for every open $h$. If there are such terms, the node $s=a_h+m_h$ is created, or $s=m_h$ if
$a_h$ is empty, and $s$ becomes the new accumulator. If $v$ is the hub $z_h$, the summation tree of
$h$ is completed by the root $a_h+\bar m_h\ge0$ and $h$ becomes closed. Here $\bar m_h$ is the
constant term of $h$ plus its terms with no eliminated variable. A constant term has no first
variable, so it is always placed at the root. If $a_h$ is empty, the tree is the two-node tree
$s=\bar m_h$, $s\ge0$. For an equation or a two-sided constraint the root is written as in
Remark~\ref{rem:forms}. Finally, the pieces $P_1,\dots,P_q$ and $v$ form the new piece $P$, and $s_{P,h}:=a_h$ for
every open $h$ whose accumulator is not empty.

Alongside the summation trees, the algorithm writes an elimination ordering $\pi'$ of $\GL$, which
certifies the width of the lifting. A partial sum is appended to $\pi'$ as soon as the node that uses
it has been created, since it appears in no later node. A variable is appended when its absorb phase
is over, since all terms in which it is the first variable have then been placed. In a merge, the
partial sum of the piece is appended first and the old accumulator second. This order matters, as
we explain on the spider below.

\begin{table}[h]\centering\small
\caption{Elimination-guided lifting on the spider along $x_4,x_3,x_6,x_5,x_1,z,x_2$. Each vertex
appended to $\pi'$ is followed by its bag. The two bags in red have four vertices.}
\label{tab:spider}
\begin{tabular}{@{}lll l@{}}
\toprule
$v$ & bag of $v$ in $\Hub$ & operations & appended to $\pi'$, and its bag\\
\midrule
$x_4$ & $\{x_4,x_3,z\}$ & absorb $s_1=x_4$ & $x_4$\ \ $\{x_4,x_3,s_1\}$\\
$x_3$ & $\{x_3,x_2,z\}$ & absorb $s_2=s_1+x_3$ & $s_1$\ \ $\{s_1,x_3,s_2\}$\\
 & & & $x_3$\ \ $\{x_3,x_2,s_2\}$\\
$x_6$ & $\{x_6,x_5,z\}$ & absorb $s_3=x_6$ & $x_6$\ \ $\{x_6,x_5,s_3\}$\\
$x_5$ & $\{x_5,x_2,z\}$ & absorb $s_4=s_3+x_5$ & $s_3$\ \ $\{s_3,x_5,s_4\}$\\
 & & & $x_5$\ \ $\{x_5,x_2,s_4\}$\\
$x_1$ & $\{x_1,x_2,z\}$ & absorb $s_5=x_1$ & $x_1$\ \ $\{x_1,x_2,s_5\}$\\
\addlinespace[2pt]
$z$ & $\{z,x_2\}$ & merge $s_6=s_2+s_4$ & $s_4$\ \ \textcolor{hubc}{$\{s_4,x_2,s_2,s_6\}$}\\
 & & & $s_2$\ \ $\{s_2,x_2,s_6\}$\\
 & & merge $s_7=s_6+s_5$ & $s_5$\ \ \textcolor{hubc}{$\{s_5,x_2,s_6,s_7\}$}\\
 & & & $s_6$\ \ $\{s_6,x_2,s_7\}$\\
 & & close $s_7+x_2\ge0$ & $s_7$\ \ $\{s_7,x_2\}$\\
\addlinespace[2pt]
$x_2$ & $\{x_2\}$ & & $x_2$\ \ $\{x_2\}$\\
\bottomrule
\end{tabular}
\end{table}

\begin{figure}[h]\centering
\begin{tikzpicture}[scale=0.76]
  \foreach \c/\t in {0/{(1) eliminate $x_4,x_3$},5.25/{(2) eliminate $x_6,x_5$},
                     10.5/{(3) eliminate $x_1$},15.75/{(4) eliminate $z$, then $x_2$}}
    \node[font=\small] at (\c,1.85) {\t};
  \node[rotate=90,font=\small] at (-2.75,0) {hub graph $\Hub$};
  \node[rotate=90,font=\small] at (-2.75,-4.3) {lifted graph $\GL$};
  \begin{scope}
    \legA
    \spiderS{a}{gone}{sv}{sv}{sv}{sv}{sv}
    \node[sz] (za) at (0,-1.2) {$z$};
    \draw[con] (za)--(a3) (za)--(a2) (za)--(a5) (za)--(a6); \draw[con,draw=hubc!20] (za)--(a4);
    \zxone{za}{a1}{con}
    \node[halo] at (a3) {}; \node[halo] at (a2) {}; \node[halo,minimum size=8.6mm] at (za) {};
    \node[font=\scriptsize] at (0,-1.95) {bag $\{x_3,x_2,z\}$};
  \end{scope}
  \begin{scope}[xshift=5.25cm]
    \legA\legB
    \spiderS{b}{gone}{gone}{sv}{sv}{gone}{sv}
    \node[sz] (zb) at (0,-1.2) {$z$};
    \draw[con] (zb)--(b2) (zb)--(b5); \draw[con,draw=hubc!20] (zb)--(b3) (zb)--(b4) (zb)--(b6);
    \zxone{zb}{b1}{con}
    \node[halo] at (b5) {}; \node[halo] at (b2) {}; \node[halo,minimum size=8.6mm] at (zb) {};
    \node[font=\scriptsize] at (0,-1.95) {bag $\{x_5,x_2,z\}$};
  \end{scope}
  \begin{scope}[xshift=10.5cm]
    \legA\legB\legC
    \spiderS{c}{gone}{gone}{sv}{gone}{gone}{sv}
    \node[sz] (zc) at (0,-1.2) {$z$};
    \draw[con] (zc)--(c2); \draw[con,draw=hubc!20] (zc)--(c3) (zc)--(c4) (zc)--(c5) (zc)--(c6);
    \zxone{zc}{c1}{con}
    \node[halo] at (c1) {}; \node[halo] at (c2) {}; \node[halo,minimum size=8.6mm] at (zc) {};
    \node[font=\scriptsize] at (0,-1.95) {bag $\{x_1,x_2,z\}$};
  \end{scope}
  \begin{scope}[xshift=15.75cm]
    \legA\legB\legC
    \spiderS{d}{gone}{gone}{sv}{gone}{gone}{gone}
    \node[sz] (zd) at (0,-1.2) {$z$};
    \draw[con] (zd)--(d2); \draw[con,draw=hubc!20] (zd)--(d3) (zd)--(d4) (zd)--(d5) (zd)--(d6);
    \zxone{zd}{d1}{con,draw=hubc!20}
    \node[halo] at (d2) {}; \node[halo,minimum size=8.6mm] at (zd) {};
    \node[font=\scriptsize] at (0,-1.95) {bag $\{z,x_2\}$};
  \end{scope}
  \begin{scope}[yshift=-4.3cm]
    \legA
    \spiderS{A}{gone}{sv}{sv}{sv}{sv}{sv}
    \node[sa] (s1) at (-1.42,-1.1) {$s_2$};
    \draw[lift] (s1)--(A3); \draw[fillE] (s1)--(A2);
    \node[halo] at (A3) {}; \node[halo] at (A2) {}; \node[halo] at (s1) {};
    \node[font=\scriptsize,align=center] at (0,-2.2) {$s_1=x_4$, $s_2=s_1+x_3$\\ bag $\{x_3,x_2,s_2\}$};
  \end{scope}
  \begin{scope}[xshift=5.25cm,yshift=-4.3cm]
    \legA\legB
    \spiderS{B}{gone}{gone}{sv}{sv}{gone}{sv}
    \node[sa] (s1) at (-1.42,-1.1) {$s_2$}; \node[sa] (s2) at (1.42,-1.1) {$s_4$};
    \draw[lift] (s2)--(B5); \draw[fillE] (s1)--(B2) (s2)--(B2);
    \node[halo] at (B5) {}; \node[halo] at (B2) {}; \node[halo] at (s2) {};
    \node[font=\scriptsize,align=center] at (0,-2.2) {$s_3=x_6$, $s_4=s_3+x_5$\\ bag $\{x_5,x_2,s_4\}$};
  \end{scope}
  \begin{scope}[xshift=10.5cm,yshift=-4.3cm]
    \legA\legB\legC
    \spiderS{C}{gone}{gone}{sv}{gone}{gone}{sv}
    \node[sa] (s1) at (-1.42,-1.1) {$s_2$}; \node[sa] (s2) at (1.42,-1.1) {$s_4$};
    \node[sa] (p3) at (0.75,1.05) {$s_5$};
    \draw[lift] (p3)--(C1); \draw[fillE] (s1)--(C2) (s2)--(C2) (p3)--(C2);
    \node[halo] at (C1) {}; \node[halo] at (C2) {}; \node[halo] at (p3) {};
    \node[font=\scriptsize,align=center] at (0,-2.2) {$s_5=x_1$\\ bag $\{x_1,x_2,s_5\}$};
  \end{scope}
  \begin{scope}[xshift=15.75cm,yshift=-4.3cm]
    \legA\legB\legC
    \spiderS{D}{gone}{gone}{sv}{gone}{gone}{gone}
    \node[sa] (s1) at (-1.42,-1.1) {$s_2$}; \node[sa] (s2) at (1.42,-1.1) {$s_4$};
    \node[sa] (p3) at (0.75,1.05) {$s_5$};
    \node[sa] (s3) at (0,-1.65) {$s_6$};
    \draw[fillE] (s1)--(D2) (s2)--(D2) (p3)--(D2) (s3)--(D2);
    \draw[lift] (s1)--(s3)--(s2) (s1)--(s2);
    \node[haloX] at (s1) {}; \node[haloX] at (s2) {}; \node[haloX] at (s3) {}; \node[haloX] at (D2) {};
    \node[font=\scriptsize,align=center] at (0,-3.05)
      {$s_6=s_2+s_4$,\ $s_7=s_6+s_5$\\ root $s_7+x_2\ge0$\\
       bag $\{s_4,x_2,s_2,s_6\}$, \textcolor{hubc}{one more}};
  \end{scope}
\end{tikzpicture}
\caption{The steps of Table~\ref{tab:spider} on the hub graph (top) and the lifted graph (bottom).
Grey regions are pieces, squares are partial sums, dotted lines are fill edges and circles mark the
largest bags.}
\label{fig:method}
\end{figure}
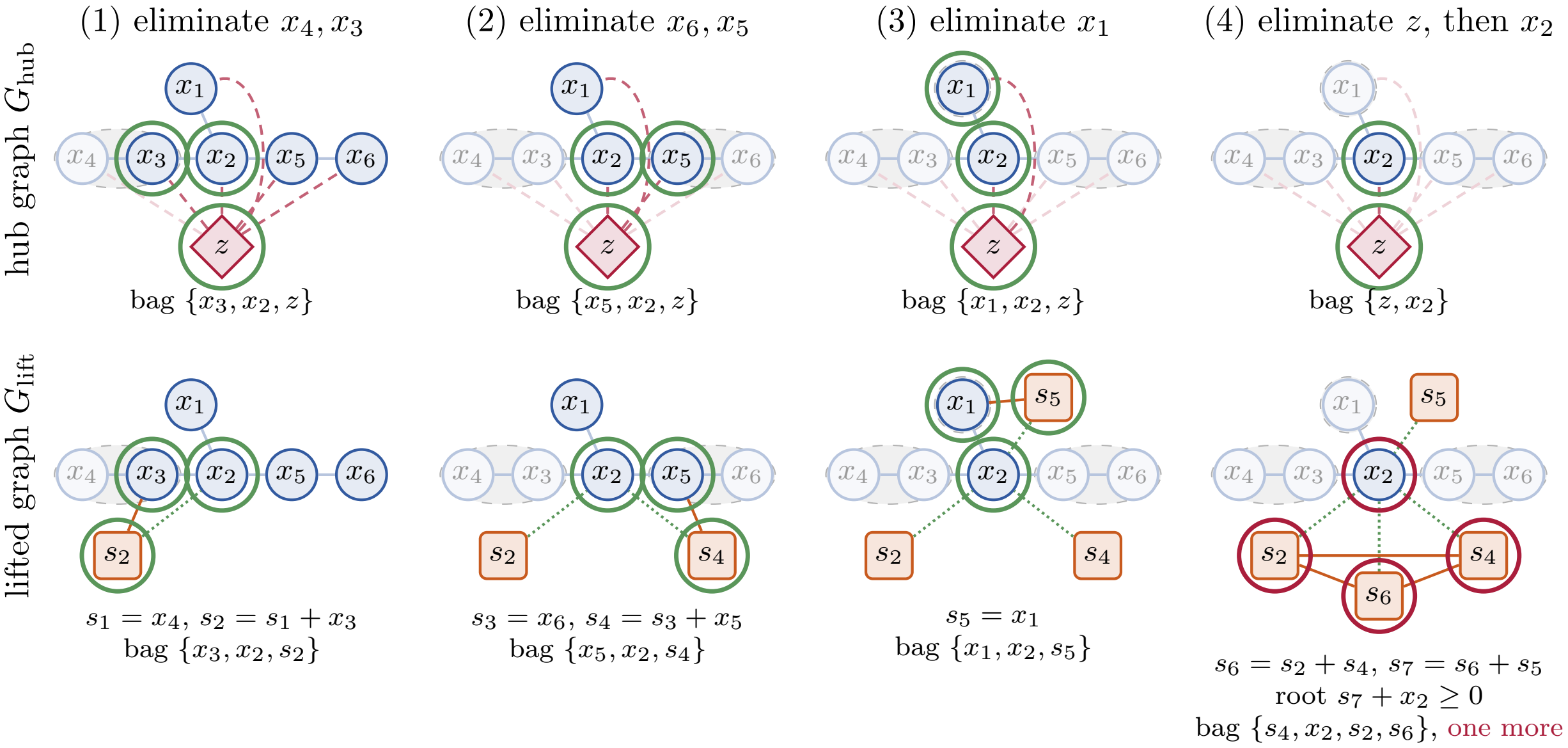

Table~\ref{tab:spider} and Figure~\ref{fig:method} run Algorithm~\ref{alg:follow} on the hub graph
of the spider along $x_4,x_3,x_6,x_5,x_1,z,x_2$, an ordering of width $2$. The first five steps
eliminate the three legs one after the other. Each leg becomes a piece with boundary $\{x_2,z\}$ and
builds its own partial sum of the budget, namely $s_2=x_4+x_3$, $s_4=x_6+x_5$ and $s_5=x_1$. Each of
these sums is adjacent only to $x_2$, the variable in the boundary of its piece. It is a local copy
of the hub, so the bags have the same size in both graphs.

When $z$ is eliminated, the three pieces meet. Their partial sums are added two at a time, and the
budget is closed. Only these additions create larger bags. When $s_4$ is eliminated, its bag
contains three partial sums of the budget, $s_4$, $s_2$ and $s_6$, where the hub graph needs only
$z$. This is the extra unit, and Theorem~\ref{thm:trees} shows that no lifting avoids it on the
spider. The partial sum $s_4$ of the second leg is eliminated before the accumulator $s_2$. At that
moment it is still adjacent only to the boundary of its own piece and to the two partial sums of the
new node. With several coupling constraints, the accumulator may by then be adjacent to many more
vertices, collected from earlier pieces, which is why this order matters.

Finally, the single-variable sums $s_1=x_4$, $s_3=x_6$ and $s_5=x_1$ can be substituted back. Each
substitution contracts an edge of $\GL$, which does not increase the width by
Theorem~\ref{thm:minor}, and the result is~\eqref{eq:spiderlift} up to renumbering. On a path
$x_1,\dots,x_n$ eliminated from one end, there is always a single piece and nothing is merged. The
algorithm then returns the running sums $s_i=s_{i-1}+x_i$, of width $2=\tw(\Hub)$.

\subsection{The width of the lifting}

\begin{theorem}[Following an ordering]\label{thm:upper}
Let $\pi$ be an elimination ordering of $\Hub$ of width $w$. Algorithm~\ref{alg:follow} returns a
lifting of $S$ and an elimination ordering $\pi'$ of its lifted graph of width at most $w+|S|$. It
runs in time $O\bigl(N+|E(\Hub)|(\min(w,|S|)+\alpha(N))+U\bigr)$, where $N=|V(\Hub)|$, $U$ is the
size of the lifting (its nodes together with the variable occurrences in the terms of $S$), and
$\alpha$ is the inverse Ackermann function from maintaining the pieces with a union-find structure.
In particular, the runtime is almost linear whenever $w$ or $|S|$ is bounded. Taking $\pi$ optimal
and using Theorem~\ref{thm:lower},
\[
\tw(\Hub)\ \le\ \wopt(S)\ \le\ \tw(\Hub)+|S| .
\]
\end{theorem}

The proof compares the bags of $\pi'$ with those of $\pi$. We show that every bag of $\pi'$ is
obtained from a bag of $\pi$ by replacing each hub by a few partial sums of its constraint, and we
count these partial sums.

\begin{proof}
\emph{Step 1. The output is a lifting.} Every term of $h$ is placed exactly once. A constant
term is part of $\bar m_h$ and is placed at the root. For a nonconstant term with first variable $v$,
if $z_h$ comes after $v$, the term is placed by the absorb phase at the step of $v$, since $h$ is then
open. Otherwise, none of the variables of the term is eliminated when $z_h$ is eliminated, and the
term is part of $\bar m_h$, placed at the root. Next, every partial sum is used by
exactly one later node. An accumulator is used by the next operation on $h$ in the same step, or it
becomes the partial sum $s_{P,h}$ of the new piece. A partial sum $s_{P,h}$ of a piece is used when
$P$ is merged into a larger piece. This happens at the latest when $z_h$ is eliminated, since
$z_h\in B_P$ by~\eqref{eq:carry}. Every node except the root thus has exactly one parent, the node
that uses its partial sum, and the parent is created later. So the nodes of $h$ form a tree rooted
at the close of $h$, with at least two nodes, and the output is a lifting in the sense of
Definition~\ref{def:lift}. A node without children is created only by the absorb phase, where it
carries the nonempty sum $m_h$, or by the close when $a_h$ is empty. In that case no term of $h$ has
been placed before, so the node carries $\bar m_h=h\neq0$. Hence every node without children carries a term. Every
variable and every partial sum is appended to $\pi'$ exactly once, so $\pi'$ is an elimination
ordering of $\GL$.

\emph{Step 2. A growing graph.} To bound the bags of $\pi'$, we may add the edges of $\GL$ gradually,
as the algorithm creates nodes. By Lemma~\ref{lem:elim}, the bag of a vertex
$u$ in $\pi'$ is determined by the paths from $u$ whose inner vertices are eliminated before $u$.
Every edge of such a path has an end that is $u$ or a vertex eliminated before $u$, so the bag of $u$
only depends on the edges having an end eliminated no later than $u$. Now every vertex of the clique
of a node (Lemma~\ref{lem:liftgraph}) is appended to $\pi'$ after the node is created. The partial
sums used by the node are appended right after it is created, and its own partial sum later. A term
is placed either at the step of its first variable, before that variable is appended, or at the root,
when none of its variables has been eliminated. Hence $\pi'$ has the same bags if we run it, step by step
alongside Algorithm~\ref{alg:follow}, on a graph that starts as $\Gc$ and receives the clique of each
node when the node is created. From now on we work with this growing graph, after the eliminations
performed so far.

\emph{Step 3. Two invariants.} We show by induction on $i$ that two invariants hold at the start of
step $i$.
\begin{itemize}
\item[(I1)] Two remaining variables are adjacent only if they are adjacent in $\Gc$ or lie in the
boundary $B_P$ of a common piece $P$.
\item[(I2)] The remaining partial sums are exactly the sums $s_{P,h}$, and the partial sums of a piece
$P$ are adjacent only to one another and to the variables of $B_P$.
\end{itemize}
Both hold at $i=1$, when there is no piece and no partial sum.

\emph{Step 4. The vertices that step $i$ touches.} Let $v=v_i$ and let $B$ be the bag of $v$ in
$\Hub$, so that $|B|\le w+1$. We split $B$ into the set $Q$ of its variables and the set of its hubs,
and we let $J$ be the set of constraints whose hubs lie in $B$. Then
\begin{equation}\label{eq:QJ}
|Q|+|J|=|B|\le w+1 .
\end{equation}
Every constraint handled in step $i$ lies in $J$. If it is carried by an adjacent piece $P_j$, its
hub lies in $B_{P_j}$ by~\eqref{eq:carry}, and $B_{P_j}\subseteq B$ by Lemma~\ref{lem:pieces}. If it
is absorbed at $v$, then $v$ is one of its variables, so its hub is a neighbor of $v$. If it is
closed at $v$, its hub is $v$. Likewise, every variable that occurs in a node created in step $i$
lies in $Q$. Such a variable lies in a term absorbed at $v$ or in $\bar m_h$. In
the first case it is $v$ or a neighbor of $v$ in $\Gc$, and in the second case it is a neighbor of
$z_h=v$. By (I1) and (I2), every variable adjacent to a vertex eliminated in step $i$ also lies in $Q$. A partial sum $s_{P_j,h}$ is
adjacent only to partial sums of $P_j$ and to variables of $B_{P_j}\subseteq Q$, and $v$ is adjacent
only to its neighbors in $\Gc$ and to variables in boundaries of pieces adjacent to $v$, which lie in
$Q$ by Lemma~\ref{lem:pieces}. Therefore every bag of step $i$ consists of variables of $Q$ and of
partial sums of constraints of $J$. It remains to count these partial sums. During step $i$, we call
a partial sum \emph{live} if it has been created and not yet eliminated, and if it was created during
step $i$ or belongs to one of the pieces $P_1,\dots,P_q$. By (I2), the partial sums
of the other pieces are not adjacent to any vertex eliminated in step $i$, so they never enter its
bags.

\emph{Step 5. Bags of the merge phase.} Consider the merge of the piece $P_j$, after the pieces $P_1,\dots,P_{j-1}$ have been merged. Let
$J_A$ be the set of constraints whose accumulator is not empty at this moment, and let $Q_A\subseteq
Q$ be the union of the boundary variables of $P_1,\dots,P_{j-1}$. By induction on $j$, the
accumulators are adjacent only to one another and to variables of $Q_A$. Let $Q_j$ be the set of
variables of $B_{P_j}$ and $J_j$ the set of constraints carried by $P_j$. The hubs of $J_j$ lie in
$B_{P_j}$ by~\eqref{eq:carry}, and $|B_{P_j}|\le w$ by Lemma~\ref{lem:pieces}, so
\begin{equation}\label{eq:piece}
|Q_j|+|J_j|\le w .
\end{equation}
For the constraints of $J_j$ that are not in $J_A$, the accumulator just becomes $s_{P_j,h}$, and no
vertex is eliminated. The other constraints, the $c:=|J_A\cap J_j|$ constraints $h^1,\dots,h^c$ of
$J_A\cap J_j$, are merged one at a time. Among the live partial sums, we call \emph{active} the
accumulators and the partial sums of $P_j$. Before the merge there are
$D:=|J_A|+|J_j|=|J_A\cup J_j|+c$ of them. Each merge of a constraint $h^\nu$
creates one partial sum and then eliminates two, $s_{P_j,h^\nu}$ and the old $a_{h^\nu}$, so it
lowers the number of active partial sums by one. The partial sums of $P_{j+1},\dots,P_q$ are not
touched, and by (I2) they are not adjacent to any vertex eliminated in this merge.

The first vertex eliminated is $s_{P_j,h^1}$. At that moment $P_j$ has not been touched yet, so by
(I2) its neighbors are the other partial sums of $P_j$, the variables of $Q_j$, and
the two other vertices $a_{h^1}$ and $s$ of the new node. Its bag thus has at most
$1+(|J_j|-1)+|Q_j|+2=|Q_j|+|J_j|+2\le w+2$ vertices, by~\eqref{eq:piece}. Every later vertex
eliminated during this merge has a bag made of variables of $Q_A\cup Q_j$ and of active partial sums.
After $s_{P_j,h^1}$ is eliminated, $D$ active partial sums remain for the elimination of $a_{h^1}$.
For every $\nu\ge2$, there are $D-\nu+1$ active partial sums before the merge of $h^\nu$, so
$D-\nu+2\le D$ once its new partial sum is created. Every bag after the first therefore has at most
$|Q_A\cup Q_j|+D=|Q_A\cup Q_j|+|J_A\cup J_j|+c$ vertices. Since $Q_A\cup Q_j\subseteq Q$,
$J_A\cup J_j\subseteq J$ and $c\le|J|$, this is at most $w+1+|J|$ by~\eqref{eq:QJ}. A merge
happens only if $J$ is not empty, so $w+2\le w+1+|J|$ as well. After the merge of $P_j$, the
accumulators are adjacent only to one another and to variables of $Q_A\cup Q_j$, which continues the
induction on $j$.

\emph{Step 6. Bags of the absorb and close phases.} After the merges, every constraint of $J$ has at
most one live partial sum, its accumulator. The absorbs are done one constraint at a time. While $h$ is absorbed, it has two live partial sums,
$a_h$ and the new $s$, and every other constraint has at most one. When $a_h$ is eliminated, its bag
therefore has at most $|Q|+|J|+1\le w+2$ vertices, and $w+2\le w+1+|J|$ since $h\in J$. When $v$ itself is eliminated at the
end of the absorbs, every constraint has at most one live partial sum, and the bag of $v$ has at most
$|Q|+|J|\le w+1$ vertices. If instead $v=z_h$ is closed, every constraint has at most one live
partial sum, and $v$ itself is not a vertex of $\GL$. The bag of $a_h$, or of $s$ if $a_h$ was empty,
consists of variables of $Q$ and of at most one partial sum per constraint of $J$, so it has at most
$|Q|+|J|\le w+1$ vertices. So every bag of step $i$ has at most $w+1+|J|\le w+1+|S|$ vertices.

\emph{Step 7. Restoring the invariants.} The new piece is $P=\{v\}\cup P_1\cup\dots\cup P_q$, and
$v$ is its last vertex, so by Lemma~\ref{lem:pieces} its boundary is $B_P=B\setminus\{v\}$. Its partial sums are the final
accumulators, which are adjacent only to one another and to variables of $Q\setminus\{v\}\subseteq
B_P$, and the partial sums of closed constraints have all been eliminated. This gives (I2). The edges between variables created in step $i$, by fill or by the cliques of new nodes,
join variables of $Q$ by Step 4. Once $v$ is eliminated they join variables of $B\setminus\{v\}=B_P$.
This gives (I1). Pieces
not adjacent to $v$ and their partial sums are not touched, and their boundaries do not change.

\emph{Step 8. Conclusion and running time.} Every bag of $\pi'$ thus has at most $w+1+|S|$ vertices, so $\pi'$ has width at most $w+|S|$.
Pre-grouping the terms of $S$ by their first variable in $\pi$ takes $O(U)$ time, for $U$ the size of the lifting. Finding and
uniting the pieces adjacent to each vertex uses at most one union-find operation per edge of $\Hub$,
for total time $O(N+|E(\Hub)|\,\alpha(N))$, and yields at most $|E(\Hub)|$ adjacent pieces across
all steps. By~\eqref{eq:piece}, each piece carries at most $\min(w,|S|)$ constraints, so if the
accumulators are initialized and reset only for the constraints touched in a step, the merge and
unite loops take $O(|E(\Hub)|\,\min(w,|S|))$ time in addition to the $O(U)$ time spent creating
nodes. The window follows by taking $\pi$ of width $\tw(\Hub)$ and applying Theorem~\ref{thm:lower}.
\end{proof}

The proof gives slightly more. A step pays only for the hubs in its own bag, so if every bag of $\pi$
contains at most $k$ hubs, the lifting has width at most $w+k$, whatever the size of $S$. In
particular, an ordering whose bags each contain at most one hub costs at
most one extra unit in total.

\section{Both ends of the window}\label{sec:limits}

Theorems~\ref{thm:lower} and~\ref{thm:upper} place the optimal lifted width in the window
$[\tw(\Hub),\tw(\Hub)+|S|]$. We now show that both ends of the window are attained when there is one
coupling constraint, and that finding an optimal lifting is hard. The extra unit comes from the
following obstruction.

\begin{lemma}[Triangle]\label{lem:triangle}
Let $v_1,v_2,v_3$ be three distinct variables of a constraint $h\in S$. For every lifting of $S$, the lifted
graph contains as a minor the graph obtained from $\Hub$ by deleting $z_h$ and adding the triangle $v_1v_2v_3$.
\end{lemma}
\begin{proof}
Let $t_1,t_2,t_3$ be nodes of $\cT_h$ at which terms containing $v_1$, $v_2$ and $v_3$ are placed, and let
$t$ be their \emph{median}, the unique node that lies on all three paths between them. Every edge
$e$ of $\cT_h$ joins a node $u$ to its parent, and we attach to it the partial sum $s_e:=s_u$. This is
a one-to-one correspondence between edges and partial sums, and by Lemma~\ref{lem:liftgraph} the
vertex $s_e$ lies in the cliques of both ends of $e$. For $i=1,2,3$, let $W_i$ consist of $v_i$
and of the partial sums $s_e$ of the edges $e$ on the path from $t_i$ to $t$. The three paths are pairwise edge-disjoint, so the three sets are pairwise disjoint. Each $W_i$ is
connected in $\GL$, since $v_i$ lies in the clique of $t_i$ and two consecutive edges of the path meet
at a node whose clique contains both partial sums. Each $W_i$ also contains a vertex of the clique of
$t$, namely $v_i$ if $t_i=t$, and otherwise the partial sum of the last edge of the path. Contracting each
$W_i$ into a single vertex therefore creates the triangle $v_1v_2v_3$. Delete the remaining partial sums of
$h$, and contract the partial sums of every other constraint into one vertex, which plays the role of
its hub, as in the proof of Theorem~\ref{thm:lower}.
\end{proof}

\begin{theorem}[Tree-shaped problems]\label{thm:trees}
Let $\Gc$ be a tree and $S=\{h\}$, where $h$ has at least three variables and every term of $h$ has
at most one variable. Let $T'$ be the smallest subtree of $\Gc$ that contains $\vars(h)$. Then
$\wopt(S)=2$ if $T'$ is a path, and $\wopt(S)=3$ otherwise. In both cases Algorithm~\ref{alg:follow}
attains $\wopt(S)$ along a suitable ordering.
\end{theorem}
\begin{proof}
The hub graph contains a cycle through $z_h$, so $\tw(\Hub)\ge2$. Eliminating the leaves of $\Gc$ one
by one, and $z_h$ when only one vertex of $\Gc$ remains, gives bags of at most three vertices, so
$\tw(\Hub)=2$. Suppose that $T'$ is a path $u_1,\dots,u_p$. First eliminate the vertices of $\Gc$
outside $T'$, from the leaves inwards, and then $u_1,\dots,u_{p-1},z_h,u_p$. Along this ordering
Algorithm~\ref{alg:follow} keeps a single piece along $T'$ and merges nothing, and all bags of $\pi'$
have at most three vertices. So $\wopt(S)=2$. Otherwise, $T'$ has a vertex $c$ of degree at least
three. Every leaf of $T'$ is a variable of $h$, since $T'$ is smallest, so three of the branches of
$T'$ at $c$ contain variables $v_1,v_2,v_3$ of $h$. In the minor of Lemma~\ref{lem:triangle}, contract each
of these three branches, without $c$, onto its variable of $h$. This gives a complete graph on
$\{c,v_1,v_2,v_3\}$, so $\wopt(S)\ge3$, and Theorem~\ref{thm:upper} attains $\tw(\Hub)+1=3$.
\end{proof}

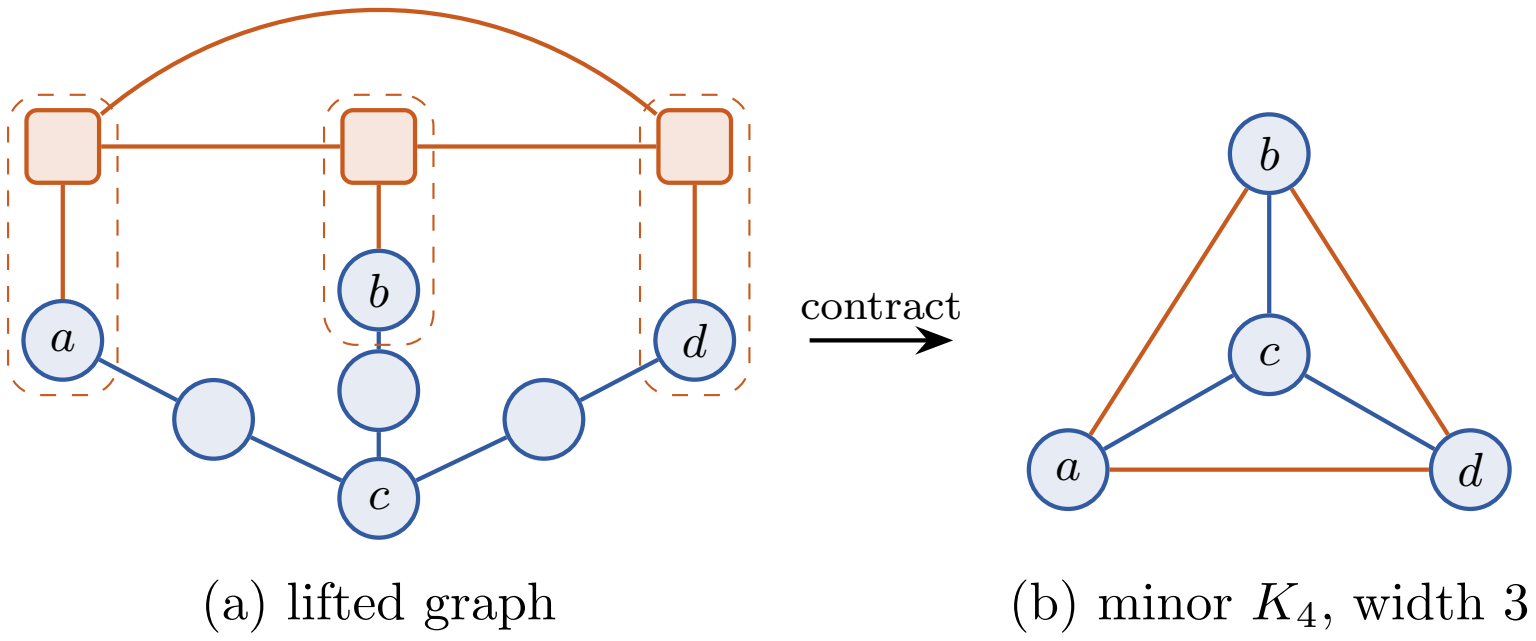
\begin{figure}[tb]\centering
\begin{tikzpicture}[scale=0.95]
  \begin{scope}
    \node[sv] (c) at (0,0) {$c$};
    \node[sv] (p) at (-1.15,0.55) {}; \node[sv] (a) at (-2.2,1.1) {$a$};
    \node[sv] (q) at (0,0.75) {};     \node[sv] (b) at (0,1.45) {$b$};
    \node[sv] (r) at (1.15,0.55) {};  \node[sv] (d) at (2.2,1.1) {$d$};
    \draw[obj] (a)--(p)--(c)--(q)--(b) (c)--(r)--(d);
    \node[sa] (sa) at (-2.2,2.45) {}; \node[sa] (sb) at (0,2.45) {}; \node[sa] (sd) at (2.2,2.45) {};
    \draw[lift] (sa)--(a) (sb)--(b) (sd)--(d) (sa)--(sb)--(sd);
    \draw[lift] (sa) to[out=40,in=140] (sd);
    \foreach \v/\s in {a/sa,b/sb,d/sd}
      \node[draw=auxc,dashed,rounded corners=6pt,fit=(\v)(\s),inner sep=2.5pt] {};
    \node[font=\small] at (0,-0.75) {(a) lifted graph};
  \end{scope}
  \draw[-{Stealth[length=2.5mm]},thick] (3.0,1.1)--(4.0,1.1) node[midway,above,font=\scriptsize]{contract};
  \begin{scope}[xshift=6.2cm]
    \node[sv] (a2) at (-1.4,0.2) {$a$}; \node[sv] (d2) at (1.4,0.2) {$d$};
    \node[sv] (b2) at (0,2.4) {$b$};   \node[sv] (c2) at (0,1.0) {$c$};
    \draw[obj] (c2)--(a2) (c2)--(b2) (c2)--(d2);
    \draw[lift] (a2)--(b2)--(d2)--(a2);
    \node[font=\small] at (0,-0.75) {(b) minor $K_4$, width $3$};
  \end{scope}
\end{tikzpicture}
\caption{The extra unit on a tree. Contracting each variable with the partial sums that collect it (a)
and contracting the branches gives a complete graph on four vertices (b).}
\label{fig:tight}
\end{figure}

On the spider, $T'$ is the whole tree, which is not a path, so the lifting~\eqref{eq:spiderlift} is
optimal. The center $x_2$ must remain while the partial sums of the three legs are added together,
as Figure~\ref{fig:tight} shows. We do not know whether the upper end $\tw(\Hub)+|S|$ is ever attained
when $|S|\ge2$. In all our experiments where the optimal width is known, it is at most
$\tw(\Hub)+1$.

\begin{proposition}[Hardness]\label{prop:hard}
Unless $\mathrm{P}=\mathrm{NP}$, no polynomial-time algorithm computes $\wopt(S)$ within an additive
constant. For fixed $w$, a lifting of width at most $\wopt(S)+|S|$ can be computed in almost linear
time when $\tw(\Hub)\le w$.
\end{proposition}
\begin{proof}
For a graph $\Gamma$ on $n$ vertices, consider $\min\sum_{ij\in E(\Gamma)}x_ix_j$ subject to
$h:=\sum_ix_i\ge0$ and $x\in[-1,1]^n$. Its core graph is $\Gamma$, and its hub graph has treewidth
$\tw(\Gamma)+1$ by~\eqref{eq:apex}. By Theorems~\ref{thm:lower} and~\ref{thm:upper}, $\wopt(\{h\})$
is $\tw(\Gamma)+1$ or $\tw(\Gamma)+2$. An algorithm computing $\wopt$ within an additive constant
would therefore compute $\tw(\Gamma)$ within an additive constant, which is NP-hard~\cite{BGHK95}.
For fixed $w$, an optimal ordering of $\Hub$ is found in linear time~\cite{Bod96}, and
Theorem~\ref{thm:upper} turns it into the required lifting.
\end{proof}

A single ordering does not always give the best lifting. Algorithm~\ref{alg:follow} makes fixed
choices at each step. It merges all adjacent pieces at once, and it keeps one partial sum per piece
and constraint. If we leave these choices free, together with the ordering and the moment at which
each constraint is closed, we obtain a larger family of liftings, which we call
\emph{extended elimination-guided liftings}. Our implementation searches this family by dynamic programming over the connected sets of $\Hub$ with
small boundary, usually under a time limit, and Section~\ref{sec:num} uses it to refine
Algorithm~\ref{alg:follow}.

Even this search can miss the optimal width. Take the star with eleven leaves and three
linear constraints over all twelve variables. Running sums from leaf to leaf reach
width $5$, which is optimal by Lemma~\ref{lem:triangle} and~\eqref{eq:apex}, while the best
extended elimination-guided lifting found by our search has width $6$. A running sum may carry a partial sum
from one leaf to another leaf that is not adjacent to it, a move that elimination-guided lifting
never makes, and we believe that this explains the gap. With one or two coupling constraints we found
no such gap. We generated $300$ random sparse graphs with $8$ to $16$ variables and one linear
constraint with three to five terms, whose variables lie far apart in the graph, and added a second
constraint with three terms to about a third of them. We compared the width of our search with an
exhaustive search over three families of summation trees, namely binary trees, trees with one term
per node and, for one constraint, trees with at most one node without terms. On the $296$ instances
that finished within five minutes, including $90$ with two constraints, no lifting in these families
was narrower. On $51$ of the $206$ instances with one constraint, no lifting in these families
reached $\tw(\Hub)$, which suggests that the upper end of the window is common.

\section{Convergence of the lifted relaxation}\label{sec:relax}

A narrow lifting is only useful if its sparse relaxation still computes good bounds. We show that the
sparse hierarchy of the lifted problem converges to the optimal value, and explain how exactness is
detected and minimizers are extracted.

We fix a lifting of $S$. After the change of variables~\eqref{eq:rescale}, every variable $v$ of the
lifted problem, an original $x_i$ or a scaled partial sum $\tilde s_t$, is constrained by
$1-v^2\ge0$. For a node $t\neq\rho$ of $\cT_h$ we write the node equation as
\[
E_t:=s_t-h_t-\sum_{c\text{ child of }t}s_c=0 ,
\]
where each $s_t$ stands for the affine expression $\delta_t\tilde s_t+\beta_t$. The lifted problem
minimizes $f$ subject to the box constraints, the constraints $g_j\notin S$, the node equations
$E_t=0$ and the root constraints, which read $R_h\ge0$, $R_h=0$ or $\ell_h\le R_h\le u_h$. Let
$C_1,\dots,C_L$ be the bags of a tree decomposition of $\GL$, for instance the bags of the ordering
$\pi'$ of Theorem~\ref{thm:upper}. Every term of $f$ and every constraint of the lifted problem has
its variables in a clique of $\GL$, hence in some bag, and we assign it to one such bag. The
\emph{sparse bound of order $r$} of the lifted problem, $p^{\rm lift}_r$, is the supremum of the
$\gamma$ such that
\begin{equation}\label{eq:sparse-cert}
f-\gamma=\sum_{k=1}^L\Bigl(\sigma_k+\sum_{g\to k}\sigma_{g,k}\,g+\sum_{v\in C_k}\tau_{v,k}(1-v^2)\Bigr)
+\sum_{h\in S}\sum_{t\neq\rho}\eta_t\,E_t ,
\end{equation}
where $\sigma_k,\sigma_{g,k},\tau_{v,k}$ are SOS polynomials in the variables of $C_k$, and we write
$g\to k$ when the inequality $g$, possibly a root inequality, is assigned to $C_k$. Every $\eta_t$ is
a polynomial in the variables of the bag assigned to $E_t$, and every product has degree at most
$2r$. A root equation $R_h=0$ and every equation $g_j=0$ outside $S$ enter like a node equation. Each bag carries the box constraints of
all its variables, which makes the hierarchy converge.

\begin{theorem}[Convergence]\label{thm:conv}
Under Assumption~\ref{ass:main}, the sparse bounds of the lifted problem satisfy
$p^{\rm lift}_r\le p^{\rm lift}_{r+1}\le p^\star$ for every $r$, and $p^{\rm lift}_r\to p^\star$ as
$r\to\infty$.
\end{theorem}
\begin{proof}
Every certificate~\eqref{eq:sparse-cert} of order $r$ is also one of order $r+1$, and its right-hand
side is nonnegative on the lifted feasible set, so $p^{\rm lift}_r\le p^{\rm lift}_{r+1}$, and
$p^{\rm lift}_r$ is at most the optimal value of the lifted problem, which is $p^\star$ by
Proposition~\ref{prop:exact}. For the convergence we use the sparse Positivstellensatz of Lasserre,
Kojima and Muramatsu~\cite{Las06,KM09} in the form of Grimm, Netzer and
Schweighofer~\cite[Corollary~5]{GNS07}. It requires three conditions. First, the bags satisfy the
running intersection property, that is, each bag meets the union of the earlier bags inside a single
earlier bag. This holds for the bags of any tree decomposition, listed so that each node comes after
its parent~\cite{VA15}. Second, the objective is a sum of polynomials in the
variables of single bags, which holds because each term of $f$ is assigned to a bag. Third, for each
bag $C_k$, the quadratic module in the variables of $C_k$ generated by the constraints assigned to
$C_k$ and by the boxes of its variables is Archimedean. This holds because,
by~\eqref{eq:ball}, it contains $|C_k|-\sum_{v\in C_k}v^2$. The equations are included as pairs of
inequalities $\pm E_t\ge0$, whose SOS multipliers combine into the polynomial multiplier $\eta_t$.
Now let $\varepsilon>0$. The polynomial $f-p^\star+\varepsilon$ is positive on the lifted feasible
set, so by~\cite[Corollary~5]{GNS07} it has a representation~\eqref{eq:sparse-cert} of some finite
order $r$, which gives $p^{\rm lift}_r\ge p^\star-\varepsilon$.
\end{proof}

The third condition explains which redundant constraints the relaxation needs. In the dense
hierarchy, any constraint that bounds all variables makes the quadratic module Archimedean. In the
sparse hierarchy, in the form of~\cite{GNS07} that we use, this must hold bag by bag, with only the constraints assigned to the bag, because a
certificate~\eqref{eq:sparse-cert} has no multiplier that involves the variables of two bags. A
partial sum $s_t$ is bounded on the feasible set, but this bound follows from the node equations of the
whole subtree of $t$, which are in general assigned to other bags. This is why we add the bound
$1-\tilde s_t^2\ge0$, although it is redundant for the lifted problem. Nothing else is needed. Since every
variable has its own box constraint, every bag contains the ball $|C_k|-\sum_{v\in C_k}v^2\ge0$ of
its own variables by~\eqref{eq:ball}. A single ball constraint on all variables, often used for the
dense hierarchy, would be a coupling constraint itself.

The original problem satisfies the same theorem, but there every coupling constraint must lie in one
bag, so a constraint over all variables forces the dense hierarchy. The sparse hierarchy of the lifted problem converges with
bags of size $\wopt(S)+1$ for an optimal lifting. At a fixed order its bound can be slightly weaker
than the dense bound of the original problem, whose single matrix couples all variables of a coupling
constraint directly. The lifting lowers the cost of each order, so higher orders come within
reach.

\begin{remark}[Tightness and extraction]\label{rem:extract}
The lifted problem is a sparse polynomial optimization problem like any other, so the tools that
detect an exact bound apply to it unchanged. Nie, Qu, Tang and Zhang~\cite{NQTZ25} characterize when
the sparse hierarchy is tight, and show that it is tight when classical optimality conditions hold
at the minimizers, or when the equations of each bag define a finite set. Extraction is also simple.
If the moment matrix of every bag has rank one, the moments of degree one form a point
$(x^\star,s^\star)$ that satisfies all lifted constraints and whose objective value equals the bound,
so it is a global minimizer of the lifted problem. The objective depends on $x$ alone and the lifted
feasible set projects onto the original one by Proposition~\ref{prop:exact}, so $x^\star$ is a global
minimizer of~\eqref{eq:pop}, and the partial sums are dropped. In our experiments we certify
optimality more directly, by a feasible point whose value matches the bound up to the accuracy of
the solver.
\end{remark}

Two other relaxations keep the core graph and impose the coupling constraint only in a weakened form.
The Lagrangian relaxation moves each coupling constraint into the objective with a multiplier, and
the nearly sparse relaxation of Chen et al.~\cite{CLMP20} adds one dense moment matrix of order one.
Their bounds do not converge to $p^\star$ in general. Appendix~\ref{app:compare} makes this precise
and shows that on matching bags the lifted bound is never below the Lagrangian one
(Proposition~\ref{prop:lagdom}).

\section{Numerical results}\label{sec:num}

We first measure the widths of our liftings on benchmark graphs, and then compare the bounds and
costs of three relaxations on nonconvex quadratic programs with a budget. Section~\ref{sec:apps} turns
to two applications. All problems satisfy Assumption~\ref{ass:main}, since all variables lie in boxes.
Appendix~\ref{app:num} gives the details of these experiments.

\subsection{Methods and setup}\label{sec:num-setup}

Our liftings come from Algorithm~\ref{alg:follow} and from the dynamic program of
Section~\ref{sec:limits}, which searches extended elimination-guided liftings. A short Julia
implementation of Algorithm~\ref{alg:follow}, which returns the lifted problem in the input format
of TSSOS, is available online\footnote{https://github.com/llorebaga/RSPOP}. Every lifting is exact by
Proposition~\ref{prop:exact}, and its width is certified by an explicit elimination ordering of its
lifted graph. Appendix~\ref{app:liftings} explains which searches we use and how optimality of a
width is proved. A lifting is computed once per sparsity pattern, and its time is not included in the
times of the relaxations.

We compare three lower bounds with the exact optimum, all computed by TSSOS~\cite{CSTSSOS} with MOSEK.
The \emph{original} relaxation is the sparse hierarchy of the original problem with term sparsity.
Correlative sparsity cannot help there, since the coupling constraint makes the graph complete, but
term sparsity still splits the matrices into smaller blocks. The \emph{Lagrangian} relaxation
(Appendix~\ref{app:lag}) moves the coupling constraints into the objective, keeps the core graph,
and searches for the best multiplier. The \emph{lifted} relaxation is the sparse hierarchy of the lifted problem of
Section~\ref{sec:relax}. The exact optimum is computed by Gurobi~\cite{gurobi}, or by mixed-integer
linear programming for the balanced cuts. Each run is stopped after $15$ minutes or $6$\,GB of memory
on the quadratic programs, and after one hour on the applications. The times include about $20$
seconds of compilation, so the times of the small problems are mostly this overhead.
Appendix~\ref{app:solvers} gives the remaining settings.

\subsection{Widths}\label{sec:num-widths}

Table~\ref{tab:widths} compares our liftings with two classical constructions. \emph{Running sums}
add the terms in the order of the variables. \emph{Clique-tree sums} add them along a tree
decomposition of the core graph computed in advance, as in the transfer variables
of~\cite{Weisser18} and the conversion of~\cite{KKMY11}. The column \emph{ours} is the narrowest
extended elimination-guided lifting found by our search. The sixteen problems have one or several
global linear budgets on standard graphs, or come from four structured models with several coupling
constraints. Appendix~\ref{app:num-widths} describes them.

\begin{table}[tb]\centering\small
\caption{Widths of the original problem and of three liftings, with a lower bound on the optimal
width. The column ours is the narrowest extended elimination-guided lifting found by our search. The
smallest width is in bold, and a dagger marks a lower bound that is attained, so that the smallest
width is optimal.}
\label{tab:widths}
\begin{tabular}{lrrrrrrr}
\toprule
problem & $n$ & $|S|$ & original & lower bound & running sums & clique-tree sums & ours\\
\midrule
\multicolumn{8}{l}{\emph{One coupling constraint}}\\
path & 20 & 1 & 19 & 2$^\dagger$ & \textbf{2} & \textbf{2} & \textbf{2}\\
star & 10 & 1 & 9 & 3$^\dagger$ & \textbf{3} & \textbf{3} & \textbf{3}\\
binary tree & 15 & 1 & 14 & 3$^\dagger$ & 5 & \textbf{3} & \textbf{3}\\
$4\times4$ grid & 16 & 1 & 15 & 5$^\dagger$ & \textbf{5} & 6 & \textbf{5}\\
$5\times5$ grid & 25 & 1 & 24 & 6$^\dagger$ & \textbf{6} & 7 & \textbf{6}\\
random graph & 30 & 1 & 29 & 6$^\dagger$ & 11 & 7 & \textbf{6}\\
\midrule
\multicolumn{8}{l}{\emph{Several coupling constraints}}\\
path & 12 & 3 & 11 & 4$^\dagger$ & 5 & \textbf{4} & \textbf{4}\\
$4\times4$ grid & 16 & 2 & 15 & 6$^\dagger$ & \textbf{6} & 8 & \textbf{6}\\
random tree & 15 & 3 & 14 & 5$^\dagger$ & 8 & 6 & \textbf{5}\\
star & 12 & 3 & 11 & 5$^\dagger$ & \textbf{5} & \textbf{5} & 6\\
\midrule
\multicolumn{8}{l}{\emph{Structured models}}\\
Ising cycle & 50 & 2 & 49 & 4$^\dagger$ & \textbf{4} & 6 & \textbf{4}\\
grid resources & 16 & 3 & 15 & 7$^\dagger$ & \textbf{7} & 10 & \textbf{7}\\
grid resources & 64 & 3 & 63 & 11$^\dagger$ & \textbf{11} & 16 & \textbf{11}\\
Rosenbrock chain & 50 & 3 & 49 & 4$^\dagger$ & 5 & \textbf{4} & \textbf{4}\\
quartic tree & 15 & 3 & 14 & 5$^\dagger$ & 9 & \textbf{5} & 6\\
quartic tree & 50 & 3 & 49 & 5 & 24 & 7 & \textbf{6}\\
\bottomrule
\end{tabular}
\end{table}

The coupling constraints make every original problem dense, with width up to $63$, while our liftings
have width at most $11$. The smallest width is proved optimal on $15$ of the $16$ problems, and our
liftings attain it on $14$. On the other two, both with three constraints, they are one unit above a
classical construction. Neither classical construction is reliable on its own. Running sums reach
width $24$ on the quartic tree with $50$ variables, and clique-tree sums reach $16$ on the $8\times8$
grid, where our liftings have widths $6$ and $11$.

\subsection{Nonconvex quadratic programs with a budget}\label{sec:num-qp}

We consider quadratic programs on $2\times k$ ladders and $3\times k$ grids,
\begin{equation}\label{eq:qp}
\min\ \sum_{ij\in E}Q_{ij}x_ix_j+c^\top x\quad\text{s.t.}\quad a^\top x\le b,\qquad x\in[-1,1]^n ,
\end{equation}
with $Q_{ij},c_i$ uniform in $[-1,1]$, $a_i$ uniform in $[0.5,1.5]$ and $b=-\frac14\sum_ia_i$, all
rounded to three decimals. The original problem has width $n-1$. The lifting has width $3$ on ladders
and $4$ on grids, which equals $\tw(\Hub)$ by~\eqref{eq:apex} and is therefore optimal. Gurobi solves
each of these problems in less than a second, so they show how close each relaxation gets.

\begin{table}[tb]\centering\small
\caption{Bounds and times (s) on the quadratic programs~\eqref{eq:qp}. The optimum is computed by
Gurobi, and at order $1$ the three relaxations agree. A run marked mem.\ ran out of memory, error
marks a solver failure, and a dash marks a run not attempted because the lower order already failed.}
\label{tab:qp}
\begin{tabular}{@{}lrrr r rr rr rr@{}}
\toprule
& & & \multicolumn{1}{c}{all three} & & \multicolumn{2}{c}{original} & \multicolumn{2}{c}{Lagrangian} & \multicolumn{2}{c}{lifted}\\
\cmidrule(lr){4-4}\cmidrule(lr){6-7}\cmidrule(lr){8-9}\cmidrule(lr){10-11}
problem & $n$ & optimum & $r=1$ & $r$ & bound & time & bound & time & bound & time\\
\midrule
\texttt{ladder2x6} & 12 & $-8.383$ & $-8.539$ & 2 & $-8.383$ & 31 & $-8.383$ & 33 & $-8.383$ & 30\\
 & & & & 3 & $-8.383$ & 128 & $-8.383$ & 34 & $-8.383$ & 32\\
\addlinespace[2pt]
\texttt{ladder2x7} & 14 & $-12.114$ & $-12.567$ & 2 & $-12.114$ & 30 & $-12.114$ & 34 & $-12.114$ & 41\\
 & & & & 3 & mem. &  & $-12.114$ & 39 & $-12.114$ & 41\\
\addlinespace[2pt]
\texttt{grid3x4} & 12 & $-7.338$ & $-8.522$ & 2 & $-7.377$ & 21 & $-7.617$ & 26 & $-7.468$ & 21\\
 & & & & 3 & $-7.375$ & 86 & $-7.617$ & 29 & $-7.338$ & 22\\
\addlinespace[2pt]
\texttt{ladder2x10} & 20 & $-13.978$ & $-14.881$ & 2 & $-13.978$ & 23 & $-13.980$ & 26 & $-13.978$ & 22\\
 & & & & 3 & mem. &  & $-13.978$ & 30 & $-13.978$ & 23\\
\addlinespace[2pt]
\texttt{ladder2x15} & 30 & $-19.667$ & $-21.235$ & 2 & $-19.709$ & 52 & $-19.744$ & 30 & $-19.718$ & 22\\
 & & & & 3 & error &  & $-19.744$ & 35 & $-19.681$ & 23\\
\addlinespace[2pt]
\texttt{ladder2x20} & 40 & $-31.139$ & $-33.300$ & 2 & $-31.211$ & 250 & $-31.261$ & 27 & $-31.239$ & 23\\
 & & & & 3 & mem. &  & $-31.261$ & 33 & $-31.189$ & 25\\
\addlinespace[2pt]
\texttt{ladder2x30} & 60 & $-44.215$ & $-47.894$ & 2 & mem. &  & $-44.216$ & 30 & $-44.215$ & 23\\
 & & & & 3 & --- &  & $-44.216$ & 41 & $-44.215$ & 25\\
\addlinespace[2pt]
\texttt{ladder2x45} & 90 & $-67.210$ & $-71.874$ & 2 & mem. &  & $-67.423$ & 35 & $-67.420$ & 23\\
 & & & & 3 & --- &  & $-67.423$ & 47 & $-67.350$ & 33\\
\addlinespace[2pt]
\texttt{grid3x15} & 45 & $-34.964$ & $-37.725$ & 2 & mem. &  & $-34.968$ & 32 & $-34.967$ & 23\\
 & & & & 3 & --- &  & $-34.965$ & 55 & $-34.964$ & 27\\
\bottomrule
\end{tabular}
\end{table}

Table~\ref{tab:qp} shows the trade-off of Section~\ref{sec:relax}. At order $2$ the original bound is
equal to or slightly better than the lifted one, but the original relaxation fails at order $3$ from
$n=14$ on and at order $2$ from $n=45$ on. The lifted relaxation reaches order $3$ on every instance in
less than a minute. Its bound of order $3$ is optimal to three digits on six of the nine instances.
It is strictly better than every bound of the original problem on six instances, and on the other
three both are optimal. The Lagrangian bound never exceeds the lifted bound of the same order and
barely improves from order $2$ to order $3$. Appendix~\ref{app:ns} adds the nearly sparse relaxation
on the same instances, where the lifted bound is again the best or tied for best.

\begin{table}[tb]\centering\small\setlength{\tabcolsep}{4pt}
\caption{Bounds and times (s) on large quadratic programs~\eqref{eq:qp}. At order $1$ the three
relaxations agree to a relative difference below $10^{-6}$, and we show the original one. The time of the Lagrangian relaxation is that of its whole search. The last column
is the gap of the lifted bound in percent, and the best bound of order $2$ is in bold. A dagger marks the best point found by Gurobi when it
stopped at $15$ minutes, and time marks a run that did not finish within $15$ minutes.}
\label{tab:large}
\begin{tabular}{@{}lr rr r rr rr r@{}}
\toprule
& & \multicolumn{2}{c}{Gurobi} & order $1$ & \multicolumn{4}{c}{order $2$} & \\
\cmidrule(lr){3-4}\cmidrule(lr){5-5}\cmidrule(lr){6-9}
problem & $n$ & optimum & time & all three & Lagrangian & time & lifted & time & gap (\%)\\
\midrule
feeder & 500 & $-343.867$ & 1 & $-359.196$ & $-343.889$ & 51 & $\mathbf{-343.886}$ & 32 & $0.005$\\
 & 1000 & $-714.621$ & 1 & $-738.511$ & $-714.622$ & 220 & $\mathbf{-714.621}$ & 71 & $0.000$\\
 & 2000 & $-1443.209$ & 4 & $-1493.257$ & $\mathbf{-1443.214}$ & 432 & $\mathbf{-1443.214}$ & 178 & $0.000$\\
\addlinespace[3pt]
ladder & 500 & $-399.527$ & 22 & $-426.256$ & $-399.822$ & 166 & $\mathbf{-399.766}$ & 78 & $0.060$\\
 & 1000 & $-831.828$ & 40 & $-872.953$ & $-832.019$ & 560 & $\mathbf{-831.929}$ & 176 & $0.012$\\
 & 2000 & $-1631.614^\dagger$ & $>900$ & $-1722.109$ & time &  & $\mathbf{-1632.126}$ & 537 & $0.031$\\
\bottomrule
\end{tabular}
\end{table}

Gurobi remains fast on much larger instances of~\eqref{eq:qp}. Table~\ref{tab:large} reports ladders
and random trees shaped like distribution feeders, with $500$ to $2000$ variables
(Appendix~\ref{app:large}). The original
relaxation of order $2$ does not finish within $15$ minutes already for $n=500$. The lifted
relaxation of order $2$ has width $3$ at every size, is solved in less than nine minutes, and is
within $0.06\%$ of the optimum wherever the optimum is known. On the largest ladder, where Gurobi
stops with a gap of $0.3\%$, the lifted bound is higher than the lower bound that Gurobi proves. The
Lagrangian bound is close to the lifted one but never above it, and its search takes longer than the
lifted solve. On these quadratic programs branch and bound is the method of choice, and the
experiments mainly show that the lifted bounds stay close to optimal at every size.

\section{Applications}\label{sec:apps}

We now apply the method to two problems, each with a single coupling constraint of a different kind,
a two-sided linear balance of binary variables and the unit sphere. In both, the Lagrangian
relaxation can be weak, because it sees the coupling constraint only through one multiplier. We
compare the original, Lagrangian and lifted relaxations of Section~\ref{sec:num-setup} with the exact
optimum, and lift the coupling constraints with equations (Remark~\ref{rem:forms}).
Appendix~\ref{app:apps} gives the data and a longer discussion.

\subsection{Balanced cuts of power networks}\label{sec:app-island}

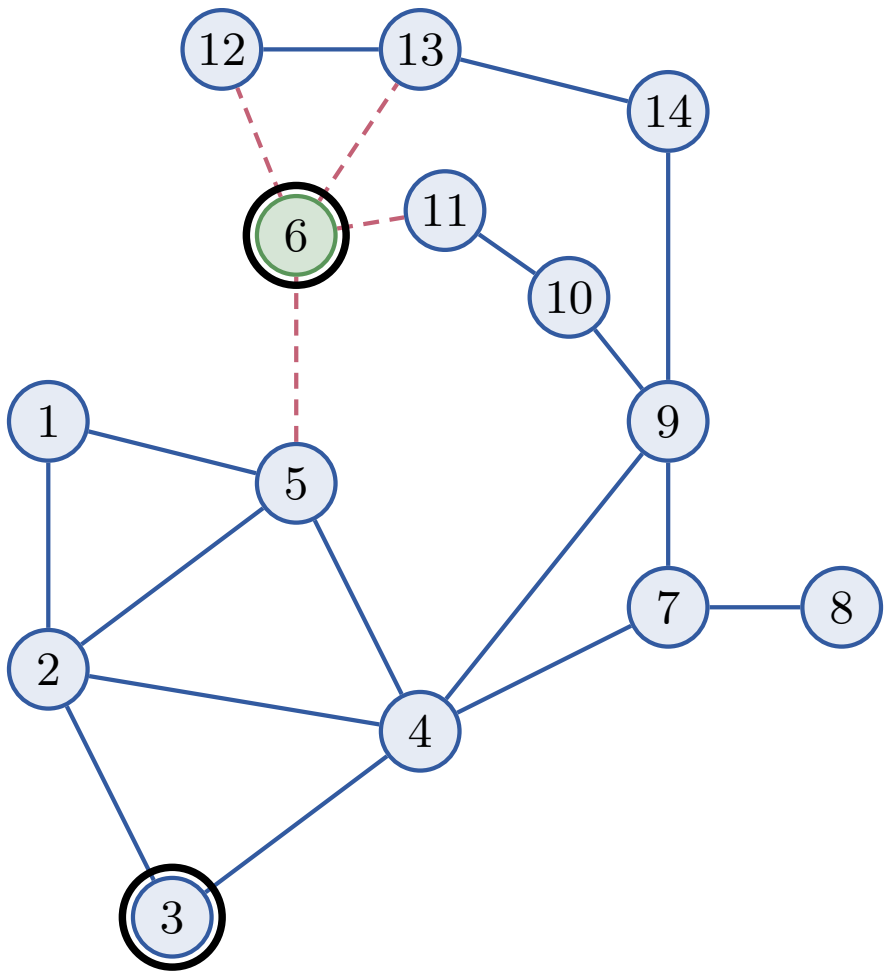
\begin{figure}[tb]\centering
\begin{tikzpicture}[scale=0.82]
  \tikzset{isA/.style={sv},isB/.style={sv,draw=bagc,fill=bagc!25},
           sep/.style={line width=1.4pt}}
  \foreach \i/\x/\y/\s in {1/0/4/isA,2/0/2/isA,3/1/0/isA,4/3/1.5/isA,5/2/3.5/isA,6/2/5.5/isB,
      7/5/2.5/isA,8/6.4/2.5/isA,9/5/4/isA,10/4.2/5/isA,11/3.2/5.7/isA,12/1.4/7/isA,13/3/7/isA,
      14/5/6.5/isA}
    \node[\s] (b\i) at (\x,\y) {\i};
  \foreach \u/\v in {1/2,1/5,2/3,2/4,2/5,3/4,4/5,4/7,4/9,7/8,7/9,9/10,9/14,10/11,12/13,13/14}
    \draw[obj] (b\u)--(b\v);
  \foreach \u/\v in {5/6,6/11,6/12,6/13}
    \draw[con] (b\u)--(b\v);
  \node[circle,draw=black,sep,minimum size=6.6mm] at (b3) {};
  \node[circle,draw=black,sep,minimum size=6.6mm] at (b6) {};
\end{tikzpicture}
\caption{The optimal balanced cut of the IEEE $14$-bus system. Cut lines are dashed, and the circled
buses must be separated. Bus $6$, shaded, forms one part on its own.}
\label{fig:island}
\end{figure}

When a large disturbance threatens a power grid, the operator can split it into islands that are
each close to balanced in power~\cite{TBGM14}. We study a simplified version, a cut of minimum weight
under a power balance. Given line weights $W_{ij}\ge0$, net power injections $P_i$ with
$\sum_iP_i=0$, two buses $i_1,i_2$ that must be separated and a tolerance $\varepsilon>0$, we solve
\begin{equation}\label{eq:island}
\min_{x\in\{-1,1\}^n}\ \sum_{ij}W_{ij}\,\frac{1-x_ix_j}{2}
\quad\text{s.t.}\quad -2\varepsilon\le\sum_iP_ix_i\le2\varepsilon,\qquad x_{i_1}=1,\quad x_{i_2}=-1.
\end{equation}
The binary condition is written as the equations $x_i^2=1$, and both sides of the balance are lifted
along one summation tree. We use the IEEE $14$-bus and $118$-bus systems and the PEGASE $1354$-bus
system~\cite{pglib}. The networks are sparse, but the balance involves almost every bus.
Figure~\ref{fig:island} shows the optimal cut of the smallest network.

\begin{table}[tb]\centering\small
\caption{Bounds and times (s) on the balanced cuts~\eqref{eq:island}. The optimum is computed by
mixed-integer linear programming, and runs marked mem.\ or time exceeded the memory or time limit.}
\label{tab:island}
\begin{tabular}{@{}lrlr rr rr@{}}
\toprule
& & & & \multicolumn{2}{c}{$r=1$} & \multicolumn{2}{c}{$r=2$}\\
\cmidrule(lr){5-6}\cmidrule(lr){7-8}
system & optimum & relaxation & width & bound & time & bound & time\\
\midrule
IEEE 14 & $0.7439$ & original & 9 & $0.5319$ & 22 & $0.7439$ & 22\\
 &  & Lagrangian & 2 & $0.5319$ & 23 & $0.5842$ & 26\\
 &  & lifted & 3 & $0.5319$ & 21 & $0.7439$ & 22\\
\addlinespace[2pt]
IEEE 118 & $0.3421$ & original & 105 & $0.1816$ & 23 & mem. & \\
 &  & Lagrangian & 4 & $0.1816$ & 28 & $0.3420$ & 31\\
 &  & lifted & 6 & $0.1816$ & 24 & $0.3421$ & 27\\
\addlinespace[2pt]
PEGASE 1354 & $10.1559$ & original & 930 & $3.8724$ & 23 & time & \\
 &  & Lagrangian & $\le12$ & $3.8723$ & 84 & $10.1558$ & 149\\
 &  & lifted & 14 & $3.8923$ & 24 & $10.1559$ & 205\\
\bottomrule
\end{tabular}
\end{table}

The lifted problems have width $3$, $6$ and $14$, against $9$, $105$ and $930$ for the original ones.
Table~\ref{tab:island} shows that the lifted relaxation of order $2$ matches the exact optimum on all
three networks. On PEGASE~$1354$, with $1352$ binary variables, it does so in less than four minutes,
while the original relaxation of order $2$ does not finish within an hour. The Lagrangian bound is far
from the optimum on IEEE~$14$, where the balance is active, and close to it on the two larger
networks, where the balance is almost inactive. The lifted relaxation is tight in both cases and needs
no search over multipliers. Appendix~\ref{app:island} describes the data and discusses the
Lagrangian bound in more detail.

\subsection{Quartic minimization on the sphere}\label{sec:app-dnls}

\begin{figure}[tb]\centering
\begin{tikzpicture}[scale=0.9]
  \tikzset{lv/.style={sv,minimum size=6.3mm,font=\scriptsize}}
  \foreach \k in {1,...,6} {
    \pgfmathtruncatemacro{\topidx}{2*\k-1}
    \pgfmathtruncatemacro{\botidx}{2*\k}
    \node[lv] (t\k) at (1.7*\k,1.25) {$x_{\topidx}$};
    \node[lv] (d\k) at (1.7*\k,0) {$x_{\botidx}$};
    \draw[obj] (t\k)--(d\k);
  }
  \foreach \k [evaluate=\k as \j using int(\k+1)] in {1,...,5}
    \draw[obj] (t\k)--(t\j) (d\k)--(d\j);
  \foreach \k in {1,...,5}
    \node[sa] (s\k) at (1.7*\k+0.85,-1.25) {$s_{\k}$};
  \foreach \k [evaluate=\k as \j using int(\k+1)] in {1,...,5}
    \draw[lift] (s\k)--(d\k) (s\k)--(t\k) (s\k)--(d\j) (s\k)--(t\j);
  \foreach \k [evaluate=\k as \j using int(\k+1)] in {1,...,4}
    \draw[lift] (s\k)--(s\j);
  \node[font=\small,anchor=west] at (10.3,-1.25) {$s_5+x_{11}^2+x_{12}^2=1$};
\end{tikzpicture}
\caption{A lifting of the sphere constraint on a ladder with $12$ vertices. The partial sum
$s_k=s_{k-1}+x_{2k-1}^2+x_{2k}^2$ adds rung $k$, with $s_0=0$, and the lifting has the optimal width
$3$.}
\label{fig:ladder}
\end{figure}
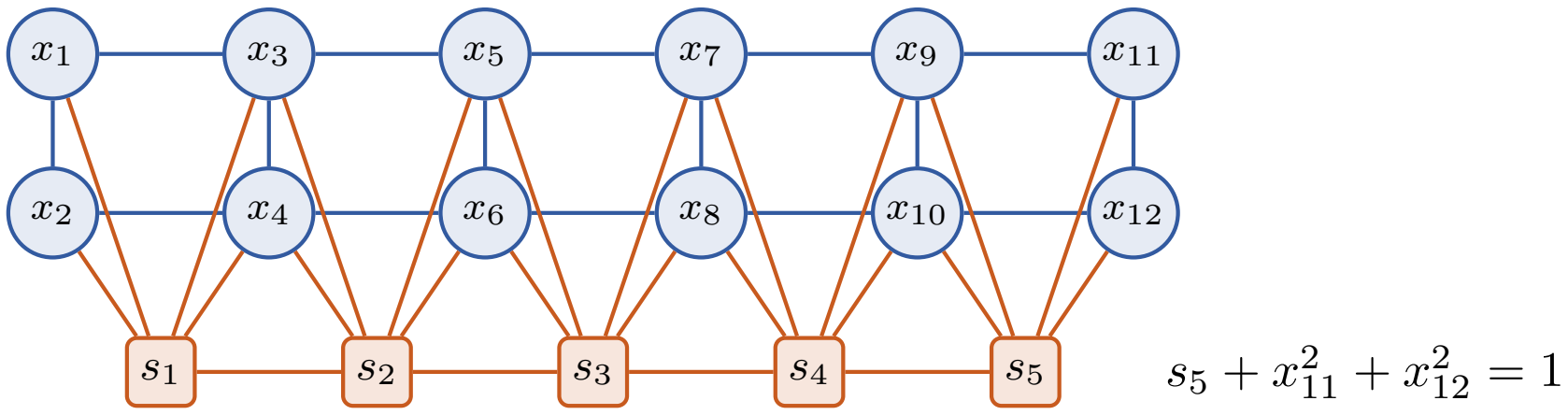

Many models in physics have a fixed norm, while the energy couples only neighboring sites of a chain
or a lattice. Their ground state is a global minimizer of a polynomial on a sphere. As a model problem
we take a graph with edge set $E$ on $n$ vertices, weights $\omega_i\ge0$ and a parameter $\kappa>0$,
and consider
\begin{equation}\label{eq:dnls}
\min_{x\in\R^n}\ \sum_{ij\in E}(x_i-x_j)^2+\sum_i\omega_ix_i^2-\frac{\kappa}{2}\sum_ix_i^4
\quad\text{s.t.}\quad\sum_{i=1}^nx_i^2=1 ,
\end{equation}
the variational problem of the discrete nonlinear Schr\"odinger equation~\cite{Kev09,SRK23}. The
quartic term is concave, so the problem has many local minima. Replacing $x_i$ by $|x_i|$ does not
increase the objective, so we may restrict to $x_i\in[0,1]$, which gives the boxes of
Assumption~\ref{ass:main}. We lift the sphere constraint along a summation tree whose partial sums lie
in $[0,1]$. The instances are chains, two-leg ladders and binary trees. Our liftings have width $2$
on chains and $3$ on ladders and binary trees, which is optimal by~\eqref{eq:apex} and
Theorem~\ref{thm:trees}. Figure~\ref{fig:ladder} shows the lifting on a ladder.

\begin{table}[tb]\centering\small\setlength{\tabcolsep}{3.4pt}
\caption{Bounds and times (s) at order $2$ for quartic minimization on the sphere~\eqref{eq:dnls}.
The original problem has width $n-1$. The columns sums and ours give the widths of running sums and
of our lifting. A dagger marks a best known value that Gurobi did not prove optimal within $15$
minutes. Runs marked mem.\ or time exceeded the memory or time limit.}
\label{tab:dnls}
\begin{tabular}{@{}lrrr rr rr rr rr@{}}
\toprule
& & \multicolumn{2}{c}{width} & & \multicolumn{1}{c}{Gurobi} & \multicolumn{2}{c}{original} &
\multicolumn{2}{c}{Lagrangian} & \multicolumn{2}{c}{lifted}\\
\cmidrule(lr){3-4}\cmidrule(lr){6-6}\cmidrule(lr){7-8}\cmidrule(lr){9-10}\cmidrule(lr){11-12}
graph & $n$ & sums & ours & optimum & time & bound & time & bound & time & bound & time\\
\midrule
\texttt{chain14} & 14 & 2 & 2 & $-1.1748$ & 2 & $-1.1768$ & 30 & $-2.0225$ & 22 & $-1.1748$ & 19\\
\texttt{chain20} & 20 & 2 & 2 & $-1.5884$ & 6 & $-1.5896$ & 23 & $-2.2950$ & 23 & $-1.5884$ & 20\\
\texttt{chain50} & 50 & 2 & 2 & $-1.4794$ & 2 & mem. &  & $-2.0287$ & 26 & $-1.4794$ & 21\\
\texttt{chain100} & 100 & 2 & 2 & $-1.3192$ & 278 & mem. &  & $-2.2581$ & 28 & $-1.3192$ & 21\\
\texttt{chain200} & 200 & 2 & 2 & $-1.5032$ & 687 & mem. &  & $-2.2029$ & 39 & $-1.5032$ & 38\\
\texttt{ladder2x20} & 40 & 6 & 3 & $-1.1667$ & 244 & mem. &  & $-2.4938$ & 26 & $-1.1667$ & 34\\
\texttt{ladder2x50} & 100 & 6 & 3 & $-0.9555^\dagger$ & $>900$ & mem. &  & $-2.7350$ & 35 & $-0.9555$ & 23\\
\texttt{bintree63} & 63 & 11 & 3 & $-2.0690$ & 26 & mem. &  & $-2.2905$ & 26 & $-2.0714$ & 22\\
\texttt{bintree255} & 255 & 20 & 3 & $-2.0551$ & 559 & mem. &  & $-2.3006$ & 47 & $-2.0585$ & 49\\
\texttt{bintree511} & 511 & 27 & 3 & $-2.1023^\dagger$ & $>900$ & time &  & $-2.4396$ & 99 & $-2.1058$ & 101\\
\bottomrule
\end{tabular}
\end{table}

Order $2$ is the lowest order at which the quartic objective can be relaxed, and
Table~\ref{tab:dnls} compares the three relaxations at this order. The original relaxation handles
only the two smallest chains. The lifted relaxation is solved in less than two minutes on every
instance, up to $511$ variables. It is exact to four digits on all chains and ladders and within
$0.2\%$ of the optimum on the binary trees. The Lagrangian bound stays $0.2$ to $1.8$ units below
the optimum, because simple measures satisfy the sphere constraint on average without lying on the
sphere (Appendix~\ref{app:lag}). A global solver does not dominate here. On the ladder with $100$
vertices and the tree with $511$ vertices Gurobi stops at the time limit, and the lifted relaxation
gives the better lower bound in a fraction of the time. On the two smaller trees Gurobi shows in turn
that the lifted bound is not exact. Branch and bound returns a point and, given time, proves it
optimal, while the lifted relaxation returns a strong bound quickly. Appendix~\ref{app:dnls}
describes the instances and shows that the lifted relaxation also leads to good points.

\section{Conclusion}\label{sec:concl}

A single constraint over all variables is enough to make the sparse moment-SOS hierarchy as expensive
as the dense one. We showed that partial sums can undo this loss, and that the price is set by the
hub graph, the sparse part of the problem with one extra vertex per coupling constraint. No
reformulation that gives each coupling constraint its own partial sums has a smaller treewidth than
the hub graph. Given an elimination
ordering of the hub graph, elimination-guided lifting exceeds its width by at most one per coupling
constraint, with a certificate and in almost linear time when the width or the number of coupling
constraints is bounded. Both bounds are attained for a single coupling constraint. This turns a choice that was made by hand, without any guarantee, into a treewidth computation with
bounds in both directions, for which good heuristics and exact methods exist. It also tells the user in advance how much a
coupling constraint will cost. The lifted problem is equivalent to the original one, and its sparse
hierarchy converges to the global optimum, while the Lagrangian and nearly sparse relaxations do not
in general.

In our experiments the lifted relaxation reaches orders that the original formulation cannot, and it
is often exact. It certifies the optimum of balanced cuts on a power network with more than a
thousand buses and of sphere problems with up to $200$ variables, and it comes within $0.2\%$ of the
optimum on trees with $511$ variables. The experiments also suggest when to use which tool. The
Lagrangian relaxation is a good choice when the coupling constraint is almost inactive, the lifting
when it binds, and branch and bound for quadratic programs of moderate size. On the hardest sphere
problems the lifted relaxation gives better lower bounds than a commercial global solver within the
same time limit.

A few questions remain open. We do not know whether the upper end $\tw(\Hub)+|S|$ of the window is
ever attained with two or more coupling constraints, and whether one extra move, carrying a partial
sum to a variable that is not adjacent to its piece, closes the gap that elimination-guided lifting
can leave with three constraints. The known convergence rates of sparse hierarchies depend on the
size of the largest bag~\cite{KMRZ}, and lifted problems may enjoy faster rates than the original
ones. On the side of applications, optimal power flow with network-wide constraints such as a total
reserve, portfolio and resource allocation models with budgets, and normalized ground states on
lattices are natural next targets. Constraints whose single terms already involve many variables,
such as low-rank couplings~\cite{BHK25,Las22}, call for other auxiliary variables, and we expect the
hub graph to be the right tool to analyze them as well.

\section*{Acknowledgements}

The author thanks Shenyuan Ma and Didier Henrion for early discussions that shaped the idea behind
this work. The author used Claude Opus 5.5 mainly to assist with the proof of the upper bound, the
development of the numerical experiments and the drafting of the manuscript. The author checked all
results and takes full responsibility for the content, analysis and conclusions.

This work has been supported by European Union's HORIZON-MSCA-2023-DN-JD programme under the Horizon
Europe (HORIZON) Marie Sk\l{}odowska-Curie Actions, grant agreement 101120296 (TENORS).

\appendix

\section{Relaxations that weaken the coupling constraint}\label{app:compare}

Section~\ref{sec:relax} shows that the sparse hierarchy of the lifted problem converges to $p^\star$.
Two other relaxations keep the bags of the core graph without adding variables, but they drop the
coupling constraints from the bags and impose them in a weaker form. This appendix shows what is lost.
The Lagrangian bound can stay strictly below $p^\star$ at every order, and on matching bags it is
never above the lifted bound (Appendix~\ref{app:lag}). Adding a dense matrix of first-order moments,
as in the nearly sparse relaxation, does not restore convergence (Appendix~\ref{app:nearly}). On the
quadratic programs of Section~\ref{sec:num-qp} the lifted bound is the best of the three
(Appendix~\ref{app:ns}).

\subsection{The Lagrangian relaxation}\label{app:lag}

The Lagrangian relaxation~\cite{Geo74,Fis81,Lem01} drops the coupling constraints and moves them into
the objective with multipliers $\lambda_h$, nonnegative for an inequality $h\ge0$ and free for an
equation. A two-sided constraint $\ell_h\le h\le u_h$ gets two nonnegative multipliers
$\lambda_+,\lambda_-$, contributing $-\lambda_+(h-\ell_h)-\lambda_-(u_h-h)$, or equivalently a single
free multiplier $\lambda=\lambda_+-\lambda_-$ with constant term $+\min(\lambda\ell_h,\lambda u_h)$.
The remaining problem
\begin{equation}\label{eq:lagr}
\min\ f-\sum_{h\in S}\lambda_hh\quad\text{s.t.}\quad g_j\ge0\ \ (g_j\notin S),\qquad x\in[-1,1]^n
\end{equation}
has the core graph as its correlative graph. Let $\varphi_r(\lambda)$ be the value of its sparse
moment relaxation~\eqref{eq:sparse-mom} of order $r$. Every $\varphi_r(\lambda)$ is at most
$p^\star$, and the \emph{Lagrangian bound} is $p^{\rm Lag}_r:=\sup_\lambda\varphi_r(\lambda)$.

To compare this bound with the lifted one, we write it on the moment side. Every variable has a box
constraint, so the localizing matrices of the boxes bound every moment of this relaxation, and of the
lifted one, by $1$ in absolute value. A moment relaxation with a nonempty bounded feasible set has no
duality gap with its SOS dual, by the conic duality argument of~\cite{JH16}, which applies verbatim to
sparse relaxations. The objective of the sparse relaxation of~\eqref{eq:lagr} is linear in the
moments and in $\lambda$, so the supremum and the minimum can be exchanged~\cite{Sion58}, and
\begin{equation}\label{eq:lag-moment}
p^{\rm Lag}_r=\min_y\bigl\{L_y(f)\ :\ y\text{ feasible for the sparse relaxation of~\eqref{eq:lagr}},\ \ L_y(h)\ge0\ \ (h\in S)\bigr\},
\end{equation}
with $L_y(h)=0$ or $\ell_h\le L_y(h)\le u_h$ for the other two forms. Each coupling constraint is thus
imposed only on average. As $r$ grows, this bound tends to
\begin{equation}\label{eq:lag-limit}
\min_\mu\Bigl\{\int f\,d\mu\ :\ \mu\text{ a probability measure on }K_{\rm core},\ \
\int h\,d\mu\ge0\ \ (h\in S)\Bigr\},
\end{equation}
where $K_{\rm core}$ is the feasible set without the coupling constraints. To see this, take a limit
point of optimal moment vectors as $r\to\infty$. On each bag its moments have positive semidefinite
moment and localizing matrices of all orders, so they are the moments of a measure on the bag's part
of $K_{\rm core}$. These measures agree on the overlaps of the bags, and the running intersection
property glues them into one probability measure on $K_{\rm core}$, as in~\cite{Las06}. The
condition $\int h\,d\mu\ge0$ passes to the limit, because every term of $h$ lies in one bag. The
value~\eqref{eq:lag-limit} is the Lagrangian dual value $\sup_\lambda\min_{x\in K_{\rm
core}}(f-\sum_h\lambda_hh)$, by the same exchange of supremum and minimum over measures. For
nonconvex problems it can be strictly smaller than $p^\star$, since a measure may satisfy
$\int h\,d\mu\ge0$ while charging points where $h<0$.

The sphere problems~\eqref{eq:dnls} of Section~\ref{sec:app-dnls} show this gap explicitly. There the
coupling constraint holds on average as soon as $\int\sum_ix_i^2\,d\mu=1$, and simple measures
satisfy this condition without lying on the sphere. Take a nonempty set $R$ of vertices, its indicator
vector $\bar x_R\in\{0,1\}^n$, and the measure $\nu=(1-\theta)\,\delta_0+\theta\,\delta_{\bar x_R}$
with $\theta=1/|R|$. Then $\int\sum_ix_i^2\,d\nu=1$, and
\begin{equation}\label{eq:lag-spurious}
\int f\,d\nu\ =\ \frac{|\partial R|+\sum_{i\in R}\omega_i}{|R|}\ -\ \frac{\kappa}{2},
\end{equation}
where $|\partial R|$ counts the edges that leave $R$. For $R=V$ this is the mean weight minus
$\kappa/2$. On the chain with $200$ vertices it equals $-1.787$, below the optimum $-1.5032$, so there
the limit~\eqref{eq:lag-limit} is strictly smaller than $p^\star$. This explains the Lagrangian column
of Table~\ref{tab:dnls}, which stays $0.2$ to $1.8$ units below the optimum.

The lifted relaxation does not suffer from this, and on matching bags it is never weaker than the
Lagrangian one.

\begin{proposition}[Lifted versus Lagrangian]\label{prop:lagdom}
Suppose that the bags of the lifted problem, restricted to $x$, are the bags used
for~\eqref{eq:lagr}, that every constraint $g_j\notin S$ is assigned to a bag whose restriction to
$x$ hosts $g_j$ in~\eqref{eq:lagr}, and that $2r\ge\deg f$ and $r\ge d_j$ for every lifted
constraint. Then $p^{\rm Lag}_r\le p^{\rm lift}_r$.
\end{proposition}
\begin{proof}
Summing the node equations of a summation tree gives the identity
\begin{equation}\label{eq:telescope}
h\ =\ R_h-\sum_{t\neq\rho}E_t ,
\end{equation}
because in $\sum_{t\neq\rho}E_t$ every partial sum cancels except those of the children of the root,
which also appear in $R_h$. A feasible $y$ of the lifted relaxation satisfies $L_y(E_t)=0$, or
$L_y(-E_t)\ge0$ in the inequality form of Remark~\ref{rem:forms}, and $L_y(R_h)\ge0$, so
$L_y(h)\ge0$ by~\eqref{eq:telescope}. Its moment and localizing matrices in the variables $x$ are
principal submatrices of those of the lifted problem, so its restriction to $x$ is feasible
for~\eqref{eq:lag-moment} with the same objective value. Since the lifted relaxation has no duality
gap, minimizing over $y$ gives $p^{\rm Lag}_r\le p^{\rm lift}_r$.
\end{proof}

In our experiments TSSOS chooses the bags of each problem on its own, so the assumption of
Proposition~\ref{prop:lagdom} is not enforced. Still, the Lagrangian bound never exceeds the lifted
bound of the same order in Tables~\ref{tab:qp}, \ref{tab:large}, \ref{tab:island}
and~\ref{tab:dnls}.

\subsection{The nearly sparse relaxation}\label{app:nearly}

The nearly sparse relaxation of Chen et al.~\cite{CLMP20} adds to~\eqref{eq:lag-moment} one dense
moment matrix $M_1(y)\succeq0$ of order one in all variables. Its cross-moments $y_{ij}$ link
variables of different bags, so it seems to restore some of the coupling. On its own, however, it
changes nothing.

\begin{remark}[First-order moments alone]\label{rem:lagrange}
Adding $M_1(y)\succeq0$ to~\eqref{eq:lag-moment} gives the same bound $p^{\rm Lag}_r$ at every order
$r\ge1$. Let $C_1,\dots,C_L$ be the bags of the tree decomposition of $\Gc$ used
in~\eqref{eq:lag-moment}, and let $\overline{G}$ be the chordal graph obtained from $\Gc$ by making
each bag $C_k$ a clique. By Definition~\ref{def:hub}, every term of $f$ and of every $h\in S$ lies
inside a single bag of $\overline{G}$, so no constraint of~\eqref{eq:lag-moment} involves
cross-clique moments $y_{ij}$ with $ij\notin E(\overline{G})$. Adding an apex vertex for the constant
monomial~$1$ to $\overline{G}$ yields a chordal graph whose maximal cliques are $\{1\}\cup C_k$ over
the inclusion-maximal bags $C_k$, and on each of them $M_1(y;C_k)\succeq0$ is already a principal
submatrix of $M_r(y;C_k)\succeq0$. By chordal positive semidefinite matrix
completion~\cite{FKMN01,VA15}, any $y$ feasible for~\eqref{eq:lag-moment} therefore extends to a
feasible point with $M_1(y)\succeq0$ and the same objective value.
\end{remark}

To make the dense matrix useful, one must also add quadratic conditions on affine couplings, such as
$L_y(h^2)=0$ for an affine equation $h=0$, as in~\cite{CLMP20}, or $L_y(h(M-h))\ge0$ for a bounded
affine inequality $0\le h\le M$. These conditions can raise the bound at finite orders, but they do
not give convergence to $p^\star$ in general. For an inequality, a measure on $K_{\rm core}$ can
satisfy both $\int h\,d\mu\ge0$ and $\int h(M-h)\,d\mu\ge0$ while charging points where $h<0$. For an
affine equation, even on disconnected variables $x_1,x_2\in\{-1,1\}$ where $x_1+x_2=1$ is
infeasible, the clique marginals $\frac34\delta_1+\frac14\delta_{-1}$ with cross-moment
$y_{12}=-\frac12$ satisfy $M_1(y)\succeq0$ and $L_y((x_1+x_2-1)^2)=0$ at every order $r$. For a
quadratic coupling such as the sphere, $h^2$ has degree four and does not appear in $M_1(y)$, and the
measures $\nu$ of Appendix~\ref{app:lag} have positive semidefinite moment matrices, so the nearly
sparse relaxation cannot exclude them either. Neither the Lagrangian nor the nearly sparse relaxation
converges to $p^\star$ in general, while the lifted one does by Theorem~\ref{thm:conv}.

\subsection{Numerical comparison}\label{app:ns}

We compare the three relaxations on the quadratic programs~\eqref{eq:qp} of Table~\ref{tab:qp}. The
nearly sparse relaxation is not available in TSSOS, so we build all three with our own code, without
term sparsity, and solve them with SDPA~\cite{SDPA} with its default tolerance $10^{-7}$. Each
variable carries its box constraint in every bag that contains it, as in~\eqref{eq:sparse-mom}. By
Remark~\ref{rem:lagrange} the matrix $M_1(y)$ alone would only give the Lagrangian bound, so the
nearly sparse relaxation also includes the valid inequality $L_y(h(M-h))\ge0$, where
$M=b+\sum_i|a_i|$ is the largest value of $h(x)=b-a^\top x$ on $[-1,1]^n$. The Lagrangian bound is
computed directly in the moment form~\eqref{eq:lag-moment}, so no search over $\lambda$ is needed.
The lifting comes from Algorithm~\ref{alg:follow} along the ordering that eliminates the ladder rung
by rung, or the grid column by column, with the hub last, which gives width $\tw(\Hub)$ in a few
milliseconds. The original relaxation is left out, since without term sparsity it is the dense
hierarchy, which is even more expensive than in Table~\ref{tab:qp}.

\begin{table}[tb]\centering\small\setlength{\tabcolsep}{5pt}
\caption{Bounds without term sparsity on the quadratic programs of Table~\ref{tab:qp}, with every
variable's box constraint attached to each bag containing it, as in~\eqref{eq:sparse-mom}, solved
with SDPA~\cite{SDPA}. A few lifted runs stop with a relative gap below $10^{-3}$, and we report
the smaller of their two objective values. The best bound of each order is in bold. The nearly sparse relaxation includes
$M_1(y)\succeq0$ and the valid quadratic inequality $L_y(h(M-h))\ge0$. Without this inequality it
would give the Lagrangian bound (Remark~\ref{rem:lagrange}).}
\label{tab:ns}
\begin{tabular}{@{}lr rrr rrr@{}}
\toprule
& & \multicolumn{3}{c}{order $2$} & \multicolumn{3}{c}{order $3$}\\
\cmidrule(lr){3-5}\cmidrule(l){6-8}
problem & optimum & Lagrangian & nearly sparse & lifted & Lagrangian & nearly sparse & lifted\\
\midrule
\texttt{ladder2x6} & $-8.383$ & $\mathbf{-8.383}$ & $\mathbf{-8.383}$ & $\mathbf{-8.383}$ & $\mathbf{-8.383}$ & $\mathbf{-8.383}$ & $\mathbf{-8.383}$\\
\texttt{ladder2x7} & $-12.114$ & $\mathbf{-12.114}$ & $\mathbf{-12.114}$ & $\mathbf{-12.114}$ & $\mathbf{-12.114}$ & $\mathbf{-12.114}$ & $\mathbf{-12.114}$\\
\texttt{grid3x4} & $-7.338$ & $-7.615$ & $-7.512$ & $\mathbf{-7.358}$ & $-7.615$ & $-7.512$ & $\mathbf{-7.338}$\\
\texttt{ladder2x10} & $-13.978$ & $-13.980$ & $\mathbf{-13.978}$ & $\mathbf{-13.978}$ & $\mathbf{-13.978}$ & $\mathbf{-13.978}$ & $\mathbf{-13.978}$\\
\texttt{ladder2x15} & $-19.667$ & $-19.743$ & $-19.723$ & $\mathbf{-19.692}$ & $-19.743$ & $-19.723$ & $\mathbf{-19.676}$\\
\texttt{ladder2x20} & $-31.139$ & $-31.257$ & $-31.243$ & $\mathbf{-31.216}$ & $-31.257$ & $-31.243$ & $\mathbf{-31.171}$\\
\texttt{ladder2x30} & $-44.215$ & $\mathbf{-44.215}$ & $\mathbf{-44.215}$ & $\mathbf{-44.215}$ & $\mathbf{-44.215}$ & $\mathbf{-44.215}$ & $\mathbf{-44.215}$\\
\texttt{ladder2x45} & $-67.210$ & $-67.222$ & $-67.222$ & $\mathbf{-67.221}$ & $-67.222$ & $-67.222$ & $\mathbf{-67.221}$\\
\texttt{grid3x15} & $-34.964$ & $\mathbf{-34.967}$ & $\mathbf{-34.967}$ & $\mathbf{-34.967}$ & $\mathbf{-34.964}$ & $\mathbf{-34.964}$ & $\mathbf{-34.964}$\\
\bottomrule
\end{tabular}
\end{table}

Table~\ref{tab:ns} matches the picture of Appendices~\ref{app:lag} and~\ref{app:nearly}. The quadratic
inequality helps at finite order, and the nearly sparse bound improves on the Lagrangian one on the
$3\times4$ grid and the $2\times15$ and $2\times20$ ladders. But on these three instances neither
bound moves from order $2$ to order $3$, while the lifted bound keeps improving and reaches the optimum
on the $3\times4$ grid. The lifted bound is the best of the three, or tied for best, at both orders on
every instance. The dense block also costs time as $n$ grows. On the $2\times45$ ladder SDPA needs
$82$ and $116$ seconds for the nearly sparse relaxation at orders $2$ and $3$, against less than $3$
seconds for the Lagrangian relaxation and $23$ and $98$ seconds for the lifted one. Some bounds are
higher than in Table~\ref{tab:qp}, because there is no term sparsity and every bag carries the boxes
of its variables.

\section{Details of the numerical experiments}\label{app:num}

This appendix completes Section~\ref{sec:num}. It explains how the liftings are computed and proved
optimal, gives the settings of the relaxations and solvers, describes the benchmark problems of
Table~\ref{tab:widths}, and adds a few facts on the large quadratic programs. The settings that are
specific to the applications are in Appendix~\ref{app:apps}.

\subsection{Computing and certifying the liftings}\label{app:liftings}

The dynamic program of Section~\ref{sec:limits} comes in two versions. The \emph{restricted} one keeps
the ordering of Algorithm~\ref{alg:follow} fixed and only refines its choices, while the
\emph{unrestricted} one also searches over orderings. For Table~\ref{tab:widths} we run
Algorithm~\ref{alg:follow} along the natural order, minimum degree, minimum fill and a few randomized
greedy orderings of $\Hub$, refine each result by the restricted program, and also run the
unrestricted program with a time limit between $400$ and $1500$ seconds. For Table~\ref{tab:qp} we
use the unrestricted program without a time limit. It takes between $86$ and $699$ seconds on the
three largest instances, where Algorithm~\ref{alg:follow} and the restricted program can end one unit
above $\tw(\Hub)$ along greedy orderings. For Table~\ref{tab:large} we use Algorithm~\ref{alg:follow}
and the restricted program along a few deterministic orderings, which takes between $13$ seconds and
about $15$ minutes. We then contract edges of the summation trees as long as the certified width does
not grow, which removes needless partial sums. The liftings of the quadratic programs were also
checked numerically at random points.

A lifting is proved optimal when its width meets the hub bound of Theorem~\ref{thm:lower}
with~\eqref{eq:apex}, or the bound obtained from the minor of Lemma~\ref{lem:triangle}. We compute
$\tw(\Hub)$ exactly when $\Hub$ has at most $30$ vertices, and otherwise use the largest of three
classical lower bounds, the minor-min-width bound~\cite{GD04}, the degeneracy and the clique number. On
grids we use the known treewidth $k$ of the $k\times k$ grid with~\eqref{eq:apex}.

\subsection{Relaxations and solvers}\label{app:solvers}

The original relaxation uses correlative sparsity on a minimum fill chordal extension and one step of
block term sparsity. Since only one step is taken, its bound can be slightly weaker than the dense
bound of the same order. It is expensive even so. At order $3$ it already needs about $3$\,GB for
$n=12$, and in Table~\ref{tab:large} it is reported at order $1$ only, since at order $2$ it does not
finish.

The Lagrangian relaxation applies TSSOS to~\eqref{eq:lagr} and maximizes $\varphi_r(\lambda)$ over
$\lambda\in[0,8]$ for an inequality and over $\lambda\in[-8,8]$ otherwise. We use golden-section
search with tolerance $0.01$ and also evaluate $\lambda=0$ and both ends of the interval. Evaluations
that MOSEK does not solve to optimality are discarded, and the search takes $18$ to $30$ evaluations.
With term sparsity $\varphi_r$ is not concave near $\lambda=0$, because the support of the objective
changes there, so the search is a heuristic. The best multipliers we found lie below $3$ in absolute
value, far from the ends $\pm8$.

In the lifted relaxation every new variable carries its box constraint, and a budget inequality is
lifted in the inequality form of Remark~\ref{rem:forms}, which has the same lifted graph. Gurobi
computes the exact optima with spatial branch and bound, a relative gap tolerance of $10^{-6}$, four
threads and a limit of $15$ minutes.

Each run is a separate process on a laptop with $32$\,GB of memory, and memory is counted above that of
an idle Julia process, about $0.5$\,GB. For the Lagrangian relaxation the limits of
Section~\ref{sec:num-setup} apply to the whole search, and all its evaluations run in one process, so
the compilation overhead is paid once. The random quadratic programs and the random graph of
Table~\ref{tab:widths} use seed $0$, and the other random instances use fixed seeds.

\subsection{Width benchmarks}\label{app:num-widths}

The sixteen problems of Table~\ref{tab:widths} are of three kinds. The first have a bilinear objective
$\sum_{ij\in E}x_ix_j$ on a path, a star, a binary tree or a grid, or with random weights on a random
graph, and one global linear budget. The second have two or three global budgets on a path, a grid, a
random tree or a star. The last are four structured models, two of them in two sizes. They are an
Ising cycle with zero magnetization, grid resource allocation with a two-sided budget and weighted
capacities, a chained Rosenbrock function, and a quartic objective on a random tree with resource
limits. In these models every equation or two-sided constraint is written as two inequalities, and
$|S|$ counts both.

On $12$ of the $14$ problems where our liftings attain the smallest width, Algorithm~\ref{alg:follow}
refined by the restricted program already suffices. On the random graph and the random tree the
unrestricted program gains one more unit. The two problems where a classical construction is
narrower are the star with three constraints, where running sums show the gap discussed at the end of
Section~\ref{sec:limits}, and the quartic tree with $15$ variables, where clique-tree sums reach $5$.
On the quartic tree with $50$ variables our width is $6$ and the lower bound is $5$, so this width is
not proved optimal.

The two sides of a two-sided constraint can also share one summation tree, as in
Remark~\ref{rem:forms}. Our liftings then have width $3$ on the Ising cycle, $6$ and $10$ on the two
grid resource problems, $3$ on the Rosenbrock chain and $4$ on both quartic trees. All six widths are
optimal for one coupling constraint per two-sided constraint, by~\eqref{eq:apex} and, for the quartic
trees, by Lemma~\ref{lem:triangle}. On the Ising cycle this is below the lower bound $4$ of
Table~\ref{tab:widths}, which holds only when the two sides have separate summation trees.

\subsection{Large quadratic programs}\label{app:large}

The instances of Table~\ref{tab:large} are drawn like those of Table~\ref{tab:qp}, but without
rounding. A feeder is a random tree grown like an electrical distribution feeder. Each new vertex
continues the current branch with probability $0.85$, and otherwise starts a new branch at a random
earlier vertex. Gurobi solves the feeders in a few seconds and the ladders with up to $1000$ variables
in less than a minute. On the ladder with $2000$ variables it stops after $15$ minutes with the lower
bound $-1636.33$, and the lifted bound $-1632.126$ lies between this bound and the best point found.
On the smallest ladder the first lifted solve stalled at the time limit, and the table reports a second
run of the same problem. The Lagrangian search takes between $51$ seconds and ten minutes, and on the
largest ladder it completes only $7$ of its $18$ evaluations in $15$ minutes.

\section{Details of the applications}\label{app:apps}

This appendix completes Section~\ref{sec:apps}. For each application it gives the background, the
data, the settings that differ from Appendix~\ref{app:num}, and a longer discussion of its table.

\subsection{Balanced cuts of power networks}\label{app:island}

Controlled islanding protects a power grid against blackouts. When a large disturbance threatens a
cascading failure, the operator splits the transmission network into islands that can survive on
their own. Each island needs its own generation and must be close to balanced in power, otherwise it
cannot keep a stable frequency. Choosing the lines to open is a hard combinatorial problem, usually
solved by mixed-integer programming with a linearized power flow~\cite{TBGM14}. A polynomial
formulation can keep the binary decisions and the nonlinear flow equations in one model, and the
moment-SOS hierarchy then gives certified bounds on the quality of a splitting. Our
model~\eqref{eq:island} keeps only the cut and the balance. It does not require the islands to be
connected or to contain generation.

The networks are taken in the versions of the PGLib-OPF library~\cite{pglib}, which are based
on~\cite{matpower,pegase}. Generation is dispatched in proportion to capacity, so that
$\sum_iP_i=0$, and $W_{ij}$ is the absolute value of the flow on line $ij$ in the resulting DC power
flow, computed without phase shifters. Since $\sum_iP_i=0$, the sum $\sum_iP_ix_i$ is twice the net
injection of the part with $x_i=1$. The buses $i_1$ and $i_2$ are the two buses farthest apart in the
network among the buses of the six generators of largest capacity, and $\varepsilon$ is $5\%$ of the
total load. After fixing $x_{i_1}$ and $x_{i_2}$, the core graph is the network without these two
buses, of width $2$, $4$ and at most $12$, and the balance couples the $10$, $106$ and $931$ remaining
buses with nonzero injection.

The liftings come from the restricted dynamic program along minimum degree and minimum fill orderings
on IEEE~$14$ and~$118$, where it takes $151$ seconds on IEEE~$118$, and from
Algorithm~\ref{alg:follow} alone on PEGASE~$1354$, where it takes $62$ seconds. Their widths $3$, $6$
and $14$ compare with the lower bounds $3$, $5$ and $7$ of Theorem~\ref{thm:lower}. Binary variables
are declared to TSSOS, which then works modulo $x_i^2=1$. The optima are computed by mixed-integer
linear programming with HiGHS~\cite{HiGHS}, after the exact linearization of the binary quadratic
objective. For the Lagrangian search the balance is first divided by its largest coefficient and the
tolerance is $10^{-4}$, since the best multiplier is very close to zero. The lifted relaxation of
order $2$ on PEGASE~$1354$ needs $8$\,GB and was run with a limit of $10$\,GB.

The Lagrangian column of Table~\ref{tab:island} depends on whether the balance is active. On
IEEE~$14$ it is, and the Lagrangian bound of order $2$ is $0.584$, far from the optimum $0.744$. On the
two larger networks the balance is almost inactive at the optimum, and the best multiplier is within
$10^{-4}$ of zero. The Lagrangian bound of order $2$ then comes within $0.003\%$ of the optimum on
IEEE~$118$ and within $0.001\%$ on PEGASE~$1354$, where it needs three quarters of the time of the
lifted relaxation. On IEEE~$118$ the bound is $0.34205$ and the optimum $0.34206$, which round to
different last digits in the table. When the coupling constraint hardly matters, the Lagrangian
relaxation is thus a good alternative, although it needs a fine search, since $\varphi_2(0)$ is close
to zero on both networks and $\varphi_2$ jumps near $\lambda=0$. A mixed-integer solver handles this
problem in less than a second after linearization. The point of the experiment is that the moment-SOS
hierarchy, which also applies to continuous and nonlinear models, reaches networks of this size once
the coupling constraint is lifted.

\subsection{Quartic minimization on the sphere}\label{app:dnls}

A quantum state, a probability distribution and the field of a conservative wave equation all have a
fixed norm. Local methods find local minima of the energy, and without a lower bound one cannot tell
whether a computed state is the ground state. The moment-SOS hierarchy provides such a bound once the
sphere no longer couples every site. Problem~\eqref{eq:dnls} describes localized states in nonlinear
optics and Bose--Einstein condensates~\cite{Kev09,LAP08,Wei99,SRK23}.

The weights $\omega_i$ are drawn uniformly from $[0,2]$, or from $[0,2.5]$ on the chain with $200$
vertices, the ladder with $100$ vertices and the two largest trees. We take $\kappa=6$ on chains and
trees and $\kappa=7$ on ladders. We enlarge all boxes by $10^{-3}$. This does not change the optimal
value, since the minimum is attained in $[0,1]^n$, and it keeps the minimizers, which have many
coordinates close to zero, away from the boundaries of the boxes. The liftings come from
Algorithm~\ref{alg:follow} alone, along the natural, reverse Cuthill--McKee, minimum degree and
minimum fill orderings with the hub last, without contracting edges. In the lifting of
Figure~\ref{fig:ladder}, eliminating the two vertices of a rung and then its partial sum, rung after
rung, gives bags of four vertices. Running sums in the natural order of the vertices are wider, with
width $6$ on ladders and up to $27$ on binary trees (column sums of Table~\ref{tab:dnls}). Term
sparsity made the lifted relaxation numerically inaccurate here, so the lifted and Lagrangian
relaxations use correlative sparsity alone. For Gurobi each quartic term is written with an
auxiliary variable $\xi_i=x_i^2$, so that it sees a nonconvex quadratic problem. The runs that Gurobi
reports as optimal still end with relative gaps between $3.6\cdot10^{-6}$ and $2.4\cdot10^{-5}$, and
their lower bounds are within $5\cdot10^{-5}$ of the best values we report.

TSSOS on the original problem handles only the two smallest chains, where its bound is slightly weaker
than the lifted one, probably because term sparsity splits its single dense matrix. From $40$
variables on it runs out of memory, and on the largest tree we stopped it after $46$ minutes without a
result. The Lagrangian bound is weak for the reason given in Appendix~\ref{app:lag}.

The lifted relaxation also helps to find good points. On the chains and ladders with at least $100$
variables, the best points were found by a local search started from the first-order moments of the
lifted relaxation. This is a rounding heuristic, not the exact extraction of Remark~\ref{rem:extract}.
These points improve on the best of $100$ random local searches by up to $21.1\%$, and Gurobi later
found points within $6\cdot10^{-5}$ of them. On the chain with $200$ variables, for instance, $100$
random starts find $-1.2411$, the relaxation certifies $-1.5032$, and the local search started from
the rounded point attains this value. The minimizers are strongly localized, with most of their mass
on one vertex, as expected for the focusing nonlinearity.

Gurobi proves optimality on eight of the ten instances, but on four of them it needs between four and
twelve minutes, where the lifted relaxation takes less than a minute. On the ladder with $100$
vertices and the binary tree with $511$ vertices it stops at the limit of $15$ minutes, with relative
gaps of $0.27\%$ and $0.24\%$. On both, the lifted relaxation gives the better lower bound, $-0.9555$
against $-0.9580$ on the ladder and $-2.1058$ against $-2.1074$ on the tree, in $23$ and $101$
seconds. On the ladder it is within $2\cdot10^{-6}$ of the best point found, which is therefore optimal
up to this tolerance. On the two smaller binary trees Gurobi shows that the lifted bound of order $2$
is not exact, with gaps of $0.12\%$ and $0.16\%$.

\bibliographystyle{plain}
\bibliography{references}

\end{document}